\documentclass[11pt]{amsart}
\usepackage[utf8]{inputenc}
\usepackage[T1]{fontenc}
\usepackage{mathptmx,courier}
\usepackage[a4paper,margin=1.05in]{geometry}
\usepackage{amsmath,amssymb,amsthm,graphicx}
\usepackage[colorlinks=true,linkcolor=blue,citecolor=blue,urlcolor=blue]{hyperref}
\newtheorem{theorem}{Theorem}[section]
\newtheorem{lemma}{Lemma}[section]
\newtheorem{corollary}{Corollary}[section]
\theoremstyle{remark}
\newtheorem{remark}{Remark}[section]
\numberwithin{equation}{section}

\newcommand{\R}{\mathbb{R}}
\newcommand{\Sph}{\mathbb{S}}
\DeclareMathOperator{\tr}{tr}

\title[Nonuniqueness of closed convex self-shrinkers]{Nonuniqueness of closed convex self-shrinkers of the flows by powers of the $r$-mean curvatures}
\author{Greg\'orio Silva Neto}
\address{Instituto de Matemática, Universidade Federal de Alagoas, Campus A. C. Simões, Maceió, AL, 57072-900, Brazil}
\email{gregorio@im.ufal.br}
\date{}

\begin{document}

\begin{abstract}
We prove the existence of nonspherical closed, strictly convex self-shrinkers in $\R^{n+1}$ for flows by powers $\sigma_r^\alpha$ of the $r$-mean curvature, where $\alpha>0$, $1\leq r\leq n-1$, and $\sigma_r$ is the $r$-th elementary symmetric function of the principal curvatures. Gao, Li and Ma proved that for $\alpha r\geq1$ the sphere is the only closed, strictly convex self-shrinker. We show that this lower bound cannot be improved. If $\frac n{n+2}<\alpha r<1$, there is a rotational example different from the sphere. For $0<\alpha r<\frac n{3(n+4)}$ there are also rotational examples, and the number of pairwise noncongruent examples grows at least as fast as $\alpha^{-1/2}$ as $\alpha\to0^+$. Finally, for every integer $l\geq2$ we obtain a smooth one-parameter family of nonspherical closed, strictly convex, rotational self-shrinkers that converges to the sphere, with $\alpha r$ converging to $\frac n{(l-1)(l+n)}$. The family with $l=2$ shows that uniqueness also fails for $\alpha r$ slightly smaller than $\frac n{n+2}$.
\end{abstract}

\maketitle
\addtolength{\abovedisplayskip}{-1pt}
\addtolength{\belowdisplayskip}{-1pt}

\section{Introduction and main results}

Let $X\colon\Sigma^n\to\R^{n+1}$, $n\geq2$, be a closed hypersurface which is strictly convex, that is, its principal curvatures $k_1,\ldots,k_n$ with respect to the inner unit normal $N$ are positive. For $1\leq r\leq n$ let
\[
\sigma_r=\sum_{i_1<\cdots<i_r}k_{i_1}\cdots k_{i_r}
\]
be the $r$-th elementary symmetric function of the principal curvatures, which is called the $r$-mean curvature of $\Sigma$. Thus $\sigma_1=H$ is the mean curvature, $2\sigma_2$ is the scalar curvature and $\sigma_n$ is the Gauss-Kronecker curvature. For $\alpha>0$ we consider the flow
\begin{equation}\label{eq-flow}
\partial_tX=\sigma_r^\alpha N .
\end{equation}
Its speed is homogeneous of degree $\alpha r$ in the principal curvatures. A hypersurface that shrinks homothetically under \eqref{eq-flow} satisfies, after rescaling,
\begin{equation}\label{eq-ss}
\sigma_r^\alpha=-\left\langle X,N\right\rangle ,
\end{equation}
and it is called a \emph{self-shrinker} of the flow \eqref{eq-flow}. The sphere $\Sph^n(\delta_n)$ of radius $\delta_n$ centered at the origin is a self-shrinker, where
\begin{equation}\label{eq-delta}
\delta_n=\binom nr^{\frac\alpha{\alpha r+1}} .
\end{equation}

For $r=n$ the self-shrinkers describe the asymptotic shape of the contracting hypersurfaces. Andrews, Guan and Ni \cite{AGN} proved that for $\alpha>\frac1{n+2}$ a closed, strictly convex hypersurface converges under the flow, after rescaling, to a self-shrinker. The uniqueness of the sphere for $\alpha=1$ is related to a conjecture of Firey \cite{Fi}, and it was proved by Andrews \cite{An} for $n=2$ and by Choi and Daskalopoulos \cite{ChD} for every $n$. Brendle, Choi and Daskalopoulos \cite{BCD} proved that for every $\alpha>\frac1{n+2}$ the sphere is the only closed, strictly convex self-shrinker. For $1\leq r\leq n-1$, Gao, Li and Ma \cite{GLM} proved that $\Sph^n(\delta_n)$ is the only closed, strictly convex self-shrinker if
\[
\alpha\geq\frac1r .
\]
As Gao, Li and Ma point out in \cite[Remark 1.5]{GLM}, the case $\alpha=1/r$ already follows from earlier work of Chow and Andrews.

In terms of the degree of the speed, the sphere is unique for $\alpha n>\frac n{n+2}$ if $r=n$, and for $\alpha r\geq1$ if $r\leq n-1$. Our first result shows that the second bound cannot be improved. A hypersurface is \emph{rotational} if it is invariant under the rotations around a line, called its axis. It is generated by a curve, its profile, and its poles are the points where it meets the axis.

\begin{theorem}\label{thm-convex}
Let $1\leq r\leq n-1$. For every $\alpha$ with
\[
\frac n{n+2}<\alpha r<1
\]
there is a closed, strictly convex, rotational self-shrinker $\Sigma^n\subset\R^{n+1}$ of the flow \eqref{eq-flow}, symmetric with respect to a hyperplane orthogonal to the axis and different from the sphere $\Sph^n(\delta_n)$.
\end{theorem}

\begin{figure}[ht]
\centering
\includegraphics[width=.62\textwidth]{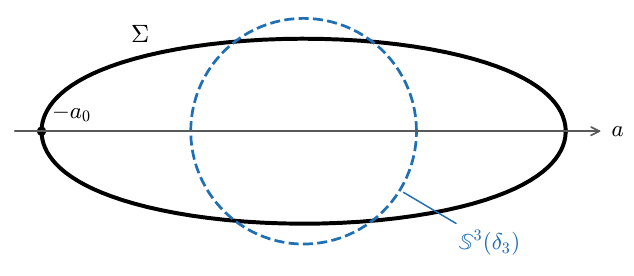}
\caption{Numerical profile of the self-shrinker of Theorem \ref{thm-convex} for $n=3$, $r=2$ and $\alpha=0.4$, and the sphere $\Sph^3(\delta_3)$. The distance from the poles to the origin is $a_0\approx2.322\,\delta_3$.}\label{fig-convex}
\end{figure}

For $r=1$ the theorem applies to the flows by the powers $H^\alpha$ of the mean curvature with $\frac n{n+2}<\alpha<1$. The profile for $n=3$, $r=2$ and $\alpha=0.4$ is shown in Figure \ref{fig-convex}. For surfaces in $\R^3$ and some powers $\alpha<1$ of the harmonic mean curvature, Anada \cite{Ana} proved that there are strictly convex self-similar solutions different from the sphere.

For the exponents in Theorem \ref{thm-convex} the sphere is linearly stable up to dilations and translations. To see this, consider the rescaled flow $\partial_\tau X=\sigma_r^\alpha N+X$, for which self-shrinkers are stationary up to tangential reparametrization. As the computation leading to \eqref{eq-linsphere} shows, the linearization of the normal velocity $\sigma_r^\alpha+\left\langle X,N\right\rangle$ at $\Sph^n(\delta_n)$ acts on spherical harmonics of degree $l$ by multiplication by
\[
\alpha r+1-\frac{\alpha r}n\,l(l+n-1) .
\]
This number is positive for $l=0$ and $l=1$, which correspond to the dilations and the translations, and it is negative for every $l\geq2$ if and only if $\alpha r>\frac n{n+2}$. Thus the self-shrinkers of Theorem \ref{thm-convex} coexist with a sphere that is linearly stable up to dilations and translations.

The linearization has a kernel for the exponents
\begin{equation}\label{eq-res}
\alpha_l=\frac n{r\,(l-1)(l+n)},\qquad l=2,3,\ldots
\end{equation}
They form a decreasing sequence that tends to zero, with $\alpha_2=\frac n{r(n+2)}$, and the interval in Theorem \ref{thm-convex} is $\alpha_2<\alpha<\frac1r$. For small exponents we obtain several self-shrinkers.

\begin{theorem}\label{thm-bands}
Let $1\leq r\leq n-1$ and let $m\geq2$ be an integer. For every $\alpha$ with
\[
0<\alpha<\alpha_{2m}
\]
there are at least $m-1$ closed, strictly convex, rotational self-shrinkers $\Sigma^n\subset\R^{n+1}$ of the flow \eqref{eq-flow}, symmetric with respect to a hyperplane orthogonal to the axis, pairwise noncongruent and different from the sphere $\Sph^n(\delta_n)$.
\end{theorem}

\begin{figure}[ht]
\centering
\includegraphics[width=.68\textwidth]{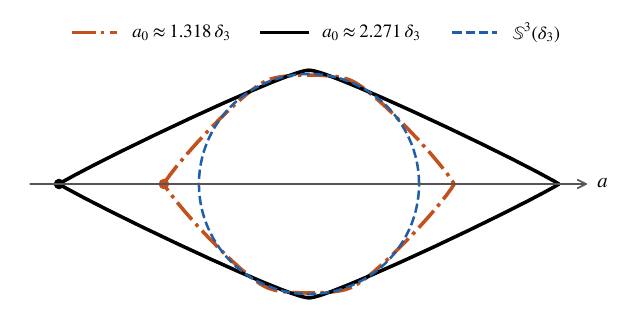}
\caption{Numerical profiles of two self-shrinkers of Theorem \ref{thm-bands} for $n=3$, $r=2$ and $\alpha=0.02$, and the sphere $\Sph^3(\delta_3)$. The distance to the origin has two critical points between a pole and the hyperplane of symmetry if $a_0\approx1.318\,\delta_3$, and one if $a_0\approx2.271\,\delta_3$.}\label{fig-multi}
\end{figure}

In particular, for every $\alpha<\alpha_4$ there is a self-shrinker different from the sphere, and the number of these self-shrinkers tends to infinity as $\alpha\to0$. The solutions constructed in the proof are distinguished by the critical points of the distance to the origin. For $k=1,\ldots,m-1$ we obtain a self-shrinker whose profile has $k$ of these points between a pole and the hyperplane of symmetry. Figure \ref{fig-multi} shows two such profiles for $n=3$, $r=2$ and $\alpha=0.02$, where $\alpha_8<\alpha<\alpha_6$ and $m=3$.

Theorem \ref{thm-bands} also gives a lower bound for the growth of the number of self-shrinkers as $\alpha\to0^+$.

\begin{corollary}\label{cor-count}
Let $1\leq r\leq n-1$ and, for $\alpha>0$, let $N_{n,r}(\alpha)$ be the number of closed, strictly convex, rotational self-shrinkers of the flow \eqref{eq-flow}, up to congruence, that are symmetric with respect to a hyperplane orthogonal to the axis and different from the sphere $\Sph^n(\delta_n)$. We allow $N_{n,r}(\alpha)=+\infty$. Then
\[
\liminf_{\alpha\to0^+}\sqrt{\alpha}\,N_{n,r}(\alpha)\geq\frac12\sqrt{\frac nr}.
\]
\end{corollary}

In Theorems \ref{thm-convex} and \ref{thm-bands} the exponent is fixed. We now let the exponent vary and obtain self-shrinkers by deforming the sphere. For each $l\geq2$ there is a smooth one-parameter family of nonspherical self-shrinkers that converges in $C^2$ to the sphere, with exponents converging to $\alpha_l$, and the deformation is in the direction of a spherical harmonic of degree $l$. For $l=2$ the family contains a self-shrinker for every exponent $\alpha\neq\alpha_2$ close to $\alpha_2$.

We write $\delta_n(\alpha)$ for the radius in \eqref{eq-delta} and let $Y_l$ be a rotational spherical harmonic of degree $l$ normalized to equal $1$ at the north pole.

\begin{theorem}\label{thm-bif}
Let $1\leq r\leq n-1$. The following assertions hold:
\begin{itemize}
\item[(i)] For every $l\geq2$ there is a smooth one-parameter family of closed, strictly convex, rotational hypersurfaces $\Sigma_t$, defined for $|t|$ small, and a smooth function $\alpha(t)$ such that $\Sigma_t$ is a self-shrinker of the flow \eqref{eq-flow} with $\alpha=\alpha(t)$, $\alpha(0)=\alpha_l$ and $\Sigma_0=\Sph^n(\delta_n(\alpha_l))$. The support functions satisfy
\[
h_t=\delta_n(\alpha(t))\left(1+tY_l+o(t)\right)
\quad\text{in }C^{3,\gamma}(\Sph^n),\qquad 0<\gamma<1.
\]
For $t\neq0$ small, $\Sigma_t$ is nonspherical, and $\Sigma_t\to\Sigma_0$ in $C^2$ as $t\to0$.
\item[(ii)] For $l=2$ there is a constant $\eta_0>0$, depending only on $n$ and $r$, such that for every $\alpha$ with $0<|\alpha-\alpha_2|<\eta_0$ the family in (i) contains a self-shrinker $\Sigma_\alpha$ of the flow \eqref{eq-flow} with this exponent, different from the sphere $\Sph^n(\delta_n)$. Moreover, $\Sigma_\alpha$ converges in $C^2$ to a sphere as $\alpha\to\alpha_2$.
\end{itemize}
\end{theorem}

\begin{remark}\label{rem-parts}
Part (i) gives self-shrinkers for the exponents $\alpha(t)$ of the family, which are determined by the equation. The statement allows all of them to be equal to $\alpha_l$, or to lie on one side of $\alpha_l$. Part (ii) says that for $l=2$ every exponent close to $\alpha_2$ is attained. Thus for each prescribed $\alpha\neq\alpha_2$ close to $\alpha_2$ there is a self-shrinker different from the sphere. In particular, there are such self-shrinkers for degrees $\alpha r$ slightly smaller than $\frac n{n+2}$, which is the lower end of the range in Theorem \ref{thm-convex}. For $\alpha=\alpha_2$ the theorem gives no self-shrinker different from the sphere, see Section \ref{sec-final}.
\end{remark}

For $r=n$ the self-shrinkers that bifurcate from the sphere were studied by Gao and Wan \cite{GW}, whose approach is inspired by Anada \cite{Ana}, and their result contains the conclusion of Theorem \ref{thm-bif}(i) for $l\geq3$. The conclusion of Theorem \ref{thm-bif}(ii) does not hold for $r=n$, see Remark \ref{rem-resgauss}.

Self-shrinkers are also solutions of a problem of Minkowski type. Let $\Sigma$ be a closed, strictly convex hypersurface and, for $\xi\in\Sph^n$, let $X(\xi)$ be the point of $\Sigma$ with outer unit normal $\xi$. The support function of $\Sigma$ is
\[
h(\xi)=\left\langle X(\xi),\xi\right\rangle=-\left\langle X,N\right\rangle .
\]
Let $g$ be the metric of the unit sphere $\Sph^n$ and let $\nabla^2h$ be the Hessian of $h$ with respect to $g$. The eigenvalues of $\nabla^2h+hg$ with respect to $g$ are the principal radii of curvature, that is, the inverses of the principal curvatures. We denote by $\sigma_j\left(\nabla^2h+hg\right)$ the symmetric functions of these eigenvalues, with $\sigma_0=1$. The function $\sigma_r$ of the principal curvatures is $\frac{\sigma_{n-r}}{\sigma_n}\left(\nabla^2h+hg\right)$. Hence \eqref{eq-ss} is
\[
h^{1/\alpha}\,\frac{\sigma_n}{\sigma_{n-r}}\left(\nabla^2h+hg\right)=1 .
\]
We write $p=1-1/\alpha$. For $r=n$ the equation is $h^{1-p}\det\left(\nabla^2h+hg\right)=1$, which is the $L_p$-Minkowski problem for a constant function on $\Sph^n$ and is called isotropic. By the theorem of Gao, Li and Ma, for $r\leq n-1$ and $1-r\leq p<1$ the only positive solution with $\nabla^2h+hg>0$ is constant. Theorem \ref{thm-convex} shows that this is false for $p$ slightly smaller than $1-r$.

\begin{corollary}\label{cor-lp}
Let $1\leq r\leq n-1$ and
\[
1-\frac{r(n+2)}n<p<1-r\qquad\text{or}\qquad p<1-\frac{3r(n+4)}n .
\]
The equation
\[
h^{1-p}\,\frac{\sigma_n}{\sigma_{n-r}}\left(\nabla^2h+hg\right)=1\qquad\text{on }\left(\Sph^n,g\right)
\]
has a nonconstant positive solution with $\nabla^2h+hg>0$.
\end{corollary}

\begin{figure}[ht]
\centering
\includegraphics[width=.78\textwidth]{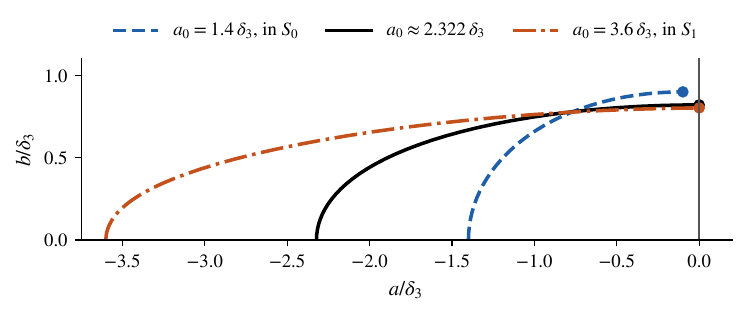}
\caption{Numerical profile curves for $n=3$, $r=2$ and $\alpha=0.4$, where $a$ is the coordinate of the axis and $b$ is the distance to it. Each curve is followed until the first of the two events. For $a_0\approx2.322\,\delta_3$ they occur together.}\label{fig-shoot}
\end{figure}

We now outline the proofs. Theorem \ref{thm-convex} is proved by a shooting argument, with $\alpha$ fixed. We start the profile curve at a point of the axis at distance $a_0>\delta_n$ from the origin and we follow it until one of two events occurs: the curve reaches a fixed hyperplane through the origin orthogonal to the axis, or its tangent becomes parallel to the axis. The steps are the following:
\begin{itemize}
\item[(1)] One of the two events always occurs, by Lemma \ref{cx-l1}. If they occur together, the curve is orthogonal to the hyperplane, and a reflection closes the hypersurface.
\item[(2)] Let $S_0$ be the set of $a_0$ for which the tangent becomes parallel to the axis first, and let $S_1$ be the set of $a_0$ for which the curve reaches the hyperplane first. These sets are open and disjoint by Lemma \ref{cx-open}. Since $(\delta_n,\infty)$ is connected, if both are nonempty there is $a_0$ outside their union, and for this $a_0$ the two events occur together. This is Lemma \ref{cx-l2}.
\item[(3)] In Section \ref{sec-near} we show that $S_0$ contains every $a_0$ close to $\delta_n$. This depends on the sign of the derivative at the equator of a rotational solution of the linearized equation on the sphere, and it is here that the condition $\alpha r>\frac n{n+2}$ appears.
\item[(4)] In Section \ref{sec-long} we show that $S_1$ contains every large $a_0$. The condition $\alpha r<1$ enters through a differential inequality for the slope of the curve.
\end{itemize}
Figure \ref{fig-shoot} shows the three cases for $n=3$, $r=2$ and $\alpha=0.4$.

For Theorem \ref{thm-bands} we count the critical points of the distance to the origin on the curve that starts at distance $a_0$, before the first event. By Lemma \ref{cx-count} this number changes only at the values of $a_0$ for which the two events occur together, and there by at most one. It is at least $m$ for $a_0$ close to $\delta_n$, by a comparison argument for the linearized equation, and it is equal to one for $a_0$ large. Hence each of the numbers $k=1,\ldots,m-1$ is attained at a value of $a_0$ for which the two events occur together.

Theorem \ref{thm-bif} is proved in Section \ref{sec-bif} with the theorem of Crandall and Rabinowitz \cite{CrR} on the bifurcation from simple eigenvalues and, for part (ii), with the computation of the derivative of the exponent along the family with $l=2$.

\section{The rotational equation}\label{sec-rot}

\subsection{The profile equation}
In this section $1\leq r\leq n-1$ and $\alpha r<1$. We consider hypersurfaces invariant under the rotations around an axis, where $a$ is the coordinate of the axis and $b>0$ is the distance to it. Let $\left(a(s),b(s)\right)$ be a profile curve parametrized by arc length, with
\[
a'=\cos\theta>0,\qquad b'=\sin\theta ,
\]
and let $N$ be the normal that points toward the axis, which is $\left(\sin\theta,-\cos\theta\right)$ in the coordinates $(a,b)$. The principal curvatures are
\[
\kappa=-\theta'\qquad\text{and}\qquad\nu=\frac{\cos\theta}b\quad\text{with multiplicity }n-1 .
\]
Let
\[
c=\binom{n-1}{r-1}\qquad\text{and}\qquad\beta=\frac{n-r}r>0,\qquad\text{so that}\quad c\beta=\binom{n-1}r .
\]
Separating the products that contain $\kappa$ from the others we obtain
\[
\sigma_r=\binom{n-1}{r-1}\kappa\,\nu^{r-1}+\binom{n-1}r\nu^r=c\,\nu^{r-1}\left(\kappa+\beta\nu\right).
\]
Where $\sigma_r>0$ equation \eqref{eq-ss} is
\begin{equation}\label{cx-eq}
c\,\nu^{r-1}\left(\kappa+\beta\nu\right)=F^{1/\alpha},\qquad F=-\left\langle X,N\right\rangle=b\cos\theta-a\sin\theta .
\end{equation}
We denote by $\mu=(c\beta)^{\frac\alpha{\alpha r+1}}$ the radius for which the cylinder $\Sph^{n-1}(\mu)\times\R$ satisfies \eqref{cx-eq}. For this cylinder $\kappa=0$, $\nu=\frac1\mu$ and $F=\mu$.

\subsection{Existence and regularity at the pole}
For $a_0>0$ let the curve start at $(a,b)=(-a_0,0)$ with $\theta=\pi/2$. Both $b$ and $\cos\theta$ vanish at the pole. Taking their quotient $\nu$ as a function of $b$ leads to an integral equation that determines the initial curvature from $a_0$. Indeed, $\cos\theta=b\nu$ and $\sin\theta=\sqrt{1-b^2\nu^2}$. Hence
\[
\frac{da}{db}=\frac{a'}{b'}=\frac{\cos\theta}{\sin\theta}=\frac{b\,\nu}{\sqrt{1-b^2\nu^2}},
\]
and since $a=-a_0$ at $b=0$, the coordinate $a$ is given by
\begin{equation}\label{cx-a}
a(b)=-a_0+\int_0^b\frac{\varrho\,\nu}{\sqrt{1-\varrho^2\nu^2}}\,d\varrho .
\end{equation}
Differentiating $b\nu=\cos\theta$ with respect to $s$ we obtain
\[
\left(\nu+b\,\frac{d\nu}{db}\right)\sin\theta=-\theta'\sin\theta=\kappa\sin\theta,\qquad\text{that is,}\qquad\kappa=\nu+b\,\frac{d\nu}{db} .
\]
Since $1+\beta=\frac nr$, equation \eqref{cx-eq} becomes $c\,\nu^{r-1}\left(b\,\frac{d\nu}{db}+\frac nr\,\nu\right)=F^{1/\alpha}$. Multiplying it by $\frac rc\,b^{n-1}$ we see that it is equivalent to
\[
\frac d{db}\left(b^n\nu^r\right)=\frac rc\,b^{n-1}F^{1/\alpha},\qquad\text{that is,}\qquad\nu^r=\frac r{c\,b^n}\int_0^bF^{1/\alpha}\varrho^{n-1}\,d\varrho .
\]
Since $\frac rc=n\binom nr^{-1}$, the change of variable $\varrho=bt$ shows that the last equation is
\begin{equation}\label{cx-T}
\nu=T(\nu),\qquad T(\nu)(b)=\left(\binom nr^{-1}\int_0^1F(bt)^{1/\alpha}\,n\,t^{n-1}\,dt\right)^{1/r},
\end{equation}
where $F=b^2\nu-a\sqrt{1-b^2\nu^2}$ and $a$ is given by \eqref{cx-a}. Let $\kappa_0>0$ be defined by $\binom nr\kappa_0^r=a_0^{1/\alpha}$. At $b=0$ we have $F(0)=-a(0)=a_0$. Since $\int_0^1n\,t^{n-1}\,dt=1$, every continuous solution of \eqref{cx-T} satisfies
\[
\nu(0)^r=\binom nr^{-1}a_0^{1/\alpha}=\kappa_0^r,\qquad\text{that is,}\qquad\nu(0)=\kappa_0 .
\]

We solve \eqref{cx-T} in the space $C^0\left([0,b_1]\right)$ with the maximum norm
\[
\left\|\nu\right\|=\max_{0\leq b\leq b_1}\left|\nu(b)\right| .
\]
Let $a_0$ vary in a compact interval of $(0,\infty)$, and let $\mathcal B$ be the closed ball $\left\|\nu-\kappa_0\right\|\leq\frac{\kappa_0}2$. We denote by $C$ positive constants that depend only on $n$, $r$, $\alpha$ and this interval, and we take $b_1$ small enough that $b\nu\leq\frac12$ for every $\nu\in\mathcal B$.

We first estimate $F$. By \eqref{cx-a} we have $0\leq a+a_0\leq Cb^2$, and $0\leq1-\sqrt{1-b^2\nu^2}\leq b^2\nu^2$. Since
\[
F-a_0=b^2\nu-\left(a+a_0\right)\sqrt{1-b^2\nu^2}-a_0\left(1-\sqrt{1-b^2\nu^2}\right),
\]
we have $\left\|F-a_0\right\|\leq Cb_1^2$. Let $F_1$ and $F_2$ be the functions that correspond to $\nu_1,\nu_2\in\mathcal B$. By the mean value theorem applied to $\frac y{\sqrt{1-y^2}}$ and $\sqrt{1-y^2}$ in $\left[0,\frac12\right]$ we obtain in the same way
\[
\left\|F_1-F_2\right\|\leq Cb_1^2\left\|\nu_1-\nu_2\right\| .
\]

For $b_1$ small, $F$ takes values in a compact interval of $(0,\infty)$, where the function $y\mapsto y^{1/\alpha}$ is Lipschitz. Since $\binom nrT(\nu)^r$ is a weighted mean of $F^{1/\alpha}$, it follows that
\[
\left\|T(\nu)-\kappa_0\right\|\leq Cb_1^2\qquad\text{and}\qquad\left\|T(\nu_1)-T(\nu_2)\right\|\leq Cb_1^2\left\|\nu_1-\nu_2\right\| .
\]
We choose $b_1$ such that $Cb_1^2\leq\frac12$ and $Cb_1^2<\frac{\kappa_0}2$ for every $a_0$ in the interval. Then $T$ maps $\mathcal B$ into itself and is a contraction, so it has a unique fixed point $\nu\in\mathcal B$. Since every continuous solution of \eqref{cx-T} satisfies $\nu(0)=\kappa_0$, it coincides with this one near $b=0$.

The derivative of $T$ with respect to $\nu$ has operator norm at most $\frac12$, so the derivative of $\nu-T(\nu)$ is invertible. By the implicit function theorem, $\nu$ depends smoothly on $a_0$ as an element of $C^0\left([0,b_1]\right)$. This holds in particular for $a_0$ in a neighborhood of $\delta_n$, which is used in Section \ref{sec-near}.

We now compute the limit of $\kappa$ at the pole. As $b\to0$ we have $F\to a_0$ and $\nu\to\kappa_0$. Since $\binom nr=\frac nr\,c$ and $\beta=\frac nr-1$, equation \eqref{cx-eq} gives
\[
\kappa=\frac{F^{1/\alpha}}{c\,\nu^{r-1}}-\beta\,\nu\longrightarrow\frac{\binom nr\kappa_0^r}{c\,\kappa_0^{r-1}}-\beta\,\kappa_0=\left(\frac nr-\beta\right)\kappa_0=\kappa_0 .
\]
Near the pole the hypersurface is the graph of the radial function $a=a\left(\left|y\right|\right)$, $y\in\R^n$. The eigenvalues of its Hessian are $a_{bb}$ and $a_b/b$, the second one with multiplicity $n-1$, where the subscript $b$ denotes the derivative with respect to $b$. By \eqref{cx-a} and since $(b\nu)_b=\kappa$, they are
\[
a_{bb}=\left(\frac{b\,\nu}{\sqrt{1-b^2\nu^2}}\right)_b=\frac\kappa{\left(1-b^2\nu^2\right)^{3/2}}\qquad\text{and}\qquad\frac{a_b}b=\frac\nu{\sqrt{1-b^2\nu^2}} .
\]
Both tend to $\kappa_0$ as $b\to0$, so the graph is $C^2$ at the pole. It is smooth by elliptic regularity, because \eqref{eq-ss} is an elliptic equation where the principal curvatures are positive.

By \eqref{eq-delta} we have $\binom nr=\delta_n^{\frac{\alpha r+1}\alpha}$. Therefore the definition of $\kappa_0$ gives, for $a_0>\delta_n$,
\begin{equation}\label{cx-pole}
a_0\,\kappa_0=\left(\frac{a_0}{\delta_n}\right)^{\frac{\alpha r+1}{\alpha r}}>1 .
\end{equation}

\subsection{Convexity and the stopping point}
We follow the curve while $a\leq0$ and $0<\theta<\pi/2$. There $F>0$ and $b$ is an increasing function of $a$. Let
\[
x=-a\in[0,a_0),\qquad u=\frac{db}{da}=\tan\theta,\qquad w=\frac\kappa{\beta\nu} .
\]
Since $\cos\theta=\frac1{\sqrt{1+u^2}}$ and $\sin\theta=\frac u{\sqrt{1+u^2}}$, we have
\[
F=\frac{b+xu}{\sqrt{1+u^2}}\qquad\text{and}\qquad\nu=\frac1{b\sqrt{1+u^2}} .
\]
By the definitions of $w$ and $\mu$, equation \eqref{cx-eq} is $c\beta\,\nu^r\left(1+w\right)=F^{1/\alpha}$, that is, $\mu^{\alpha r+1}\left(1+w\right)^\alpha=\nu^{-\alpha r}F$. Moreover, $u_a=\frac{\theta'}{\cos^3\theta}=-\left(1+u^2\right)^{3/2}\beta\nu w$. Thus equation \eqref{cx-eq} and the definition of $\kappa$ are
\begin{gather}
b^{\alpha r}\left(b+xu\right)\left(1+u^2\right)^{-\frac{1-\alpha r}2}=\mu^{\alpha r+1}\left(1+w\right)^\alpha,\label{cx-e1}\\
u_a=-\frac{\beta\left(1+u^2\right)}b\,w ,\label{cx-e2}
\end{gather}
where the subscript $a$ denotes the derivative with respect to $a$. We take the logarithmic derivative of \eqref{cx-e1} with respect to $a$. Since $b_a=u$ and $(b+xu)_a=x\,u_a$, we obtain
\[
\frac{\alpha\,w_a}{1+w}=\frac{\alpha r\,u}b+\frac{x\,u_a}{b+xu}-\left(1-\alpha r\right)\frac{u\,u_a}{1+u^2} .
\]
Using \eqref{cx-e2} and the identity
\[
\frac{x\left(1+u^2\right)}{b+xu}=u+\frac{x-bu}{b+xu}
\]
we conclude that
\begin{equation}\label{cx-e3}
\frac{\alpha\,b\,w_a}{1+w}=\alpha r\,u\left(1-\beta w\right)-\beta w\,\frac{x-bu}{b+xu} .
\end{equation}

The condition $\sigma_r>0$ gives $\kappa>-\beta\nu$. The next lemma shows that $\kappa$ remains positive while we follow the curve.

\begin{lemma}\label{cx-l1}
While $a\leq0$ and $0\leq\theta<\pi/2$ we have $w>0$. In particular $\kappa>0$, the function $\theta$ is strictly decreasing and $b$ is a strictly concave function of $a$. For every $a_0>\delta_n$ the curve reaches $\left\{a=0\right\}$ or $\left\{\theta=0\right\}$.
\end{lemma}

\begin{proof}
At the starting point $\beta w=1$, so $w>0$ close to it. We write \eqref{cx-e3} as
\[
w_a=\frac{r\left(1+w\right)u}b-q\,w,\qquad\text{where}\qquad q=\frac{\beta\left(1+w\right)}{\alpha\,b}\left(\alpha r\,u+\frac{x-bu}{b+xu}\right).
\]
Suppose that $w$ vanishes, and let $a_2$ be the first value of $a$ with $w=0$. Let $a_1<a_2$ be such that $w>0$ in $[a_1,a_2)$. In $[a_1,a_2]$ the functions $b$, $u$ and $w$ are continuous, $u\geq0$ and $b+xu\geq b>0$. Hence there is a constant $C>0$ such that $\left|q\right|\leq C$, and since $w\geq0$ we obtain $w_a\geq-Cw$, that is, $\left(e^{Ca}w\right)_a\geq0$. Therefore
\[
w(a_2)\geq e^{-C\left(a_2-a_1\right)}\,w(a_1)>0 ,
\]
which is a contradiction. Thus $w>0$. Since $\kappa=\beta\nu w$ and $\theta'=-\kappa$, we have $\kappa>0$ and $\theta$ is strictly decreasing. By \eqref{cx-e2}, $u_a<0$, so $b$ is a strictly concave function of $a$.

We now show that the curve reaches $\left\{a=0\right\}$ or $\left\{\theta=0\right\}$. Fix a point of the curve with $a=a_1<0$ and $\theta=\theta_1\in\left(0,\frac\pi2\right)$. After this point, while $a<0$ and $\theta>0$, we have $\theta\leq\theta_1$. Hence $a'\geq\cos\theta_1$, and the length of this part of the curve is at most $\frac{a_0}{\cos\theta_1}$. Moreover, since $b$ is increasing and concave as a function of $a$,
\[
b(a_1)\leq b\leq b(a_1)+a_0\tan\theta_1\qquad\text{and}\qquad F=b\cos\theta-a\sin\theta\geq b(a_1)\cos\theta_1>0 .
\]
By \eqref{cx-eq}, $\kappa$ is a smooth function of $(a,b,\theta)$ where $b>0$, $\cos\theta>0$ and $F>0$. Thus the curve is a solution of the smooth system
\begin{equation}\label{cx-sys}
a'=\cos\theta,\qquad b'=\sin\theta,\qquad\theta'=-\kappa(a,b,\theta),
\end{equation}
and it remains in a compact subset of the domain of this system. Therefore the solution extends until $a=0$ or $\theta=0$.
\end{proof}

By Lemma \ref{cx-l1} the curve reaches $\left\{a=0\right\}$ or $\left\{\theta=0\right\}$. We call the first point where this happens the \emph{stopping point}, and we follow the curve only up to it. If $\theta=0$ at the stopping point, we denote by $-x_*\leq0$ the value of $a$ where the curve reaches $\theta=0$ for the first time. If the curve reaches $a=0$ with $\theta>0$, we set $x_*=0$. In both cases the curve is described by $x\in[x_*,a_0)$.

Let $S_0$ be the set of $a_0>\delta_n$ for which $\theta=0$ and $a=-x_*<0$ at the stopping point, and let $S_1$ be the set of $a_0>\delta_n$ for which $a=0$ and $\theta>0$ at the stopping point. For the remaining values of $a_0$ we have $a=\theta=0$ at the stopping point, that is, $x_*=0$ and the curve reaches the hyperplane $\left\{a=0\right\}$ orthogonally.

The next lemma shows that each of the first two cases is preserved by small changes of $a_0$.

\begin{lemma}\label{cx-open}
The sets $S_0$ and $S_1$ are disjoint and open.
\end{lemma}

\begin{proof}
The sets are disjoint by definition. Consider the curve that starts at distance $\bar a_0\in S_0\cup S_1$, and let $s=0$ correspond to the pole and $s=\bar s$ to the stopping point.

We first show that the curves that start close to this one are defined beyond $\bar s$. There is $b_1>0$ such that, for every $a_0$ close to $\bar a_0$, the solution $\nu$ of \eqref{cx-T} is defined in $[0,b_1]$ and depends continuously on $a_0$. Since $\cos\theta=b\nu$ and $a$ is given by \eqref{cx-a}, the same holds for the curve in $0\leq b\leq b_1$. After the point with $b=b_1$, the curve is a solution of the smooth system \eqref{cx-sys}, which is defined in the open set where $b>0$, $\cos\theta>0$ and $F>0$. The curve that starts at $\bar a_0$ is in this set at the stopping point, since $F=b$ if $\theta=0$ and $F=b\cos\theta$ if $a=0$. Hence it extends to $\left[0,\bar s+\varepsilon\right]$ for some $\varepsilon>0$. By the continuous dependence of the solutions on the initial data, for $a_0$ close to $\bar a_0$ the curve is also defined in $\left[0,\bar s+\varepsilon\right]$ and depends continuously on $a_0$ in this interval.

If $\bar a_0\in S_0$, then $\theta'=-\kappa<0$ at $\bar s$ by Lemma \ref{cx-l1}. For $\varepsilon$ small we have $\theta<0$ at $\bar s+\varepsilon$ and $a<0$ in $\left[0,\bar s+\varepsilon\right]$. By continuity the same holds for $a_0$ close to $\bar a_0$. Thus the curve reaches $\theta=0$ while $a<0$, and $a_0\in S_0$.

If $\bar a_0\in S_1$, then $a'=\cos\theta>0$ at $\bar s$. For $\varepsilon$ small we have $a>0$ at $\bar s+\varepsilon$ and $\theta>0$ in $\left[0,\bar s+\varepsilon\right]$. By continuity the same holds for $a_0$ close to $\bar a_0$. Thus the curve reaches $a=0$ while $\theta>0$, and $a_0\in S_1$.
\end{proof}

By the next lemma, Theorem \ref{thm-convex} is reduced to showing that both sets are nonempty.

\begin{lemma}\label{cx-l2}
If $S_0$ and $S_1$ are not empty, there is a closed, strictly convex, rotational self-shrinker of the flow \eqref{eq-flow}, symmetric with respect to a hyperplane orthogonal to the axis and different from the sphere $\Sph^n(\delta_n)$.
\end{lemma}

\begin{proof}
Since $(\delta_n,\infty)$ is connected and the sets $S_0$ and $S_1$ are nonempty, disjoint and open by Lemma \ref{cx-open}, there is $a_0>\delta_n$ outside $S_0\cup S_1$. For this $a_0$ we have $a=\theta=0$ at the stopping point $s=\bar s$. Consider the reflected curve
\[
\left(\hat a,\hat b,\hat\theta\right)(s)=\left(-a,b,-\theta\right)(2\bar s-s),\qquad\bar s\leq s\leq2\bar s .
\]
The functions $F=b\cos\theta-a\sin\theta$ and $\nu=\frac{\cos\theta}b$ do not change when $(a,\theta)$ is replaced by $(-a,-\theta)$, hence $\kappa$ does not change by \eqref{cx-eq}, and the reflected curve is a solution of \eqref{cx-sys}. At $s=\bar s$ it coincides with the original curve, because $a=\theta=0$ there. By uniqueness the two curves together form a smooth solution of \eqref{cx-sys}. This solution joins the poles $a=-a_0$ and $a=a_0$, and $b$ is a positive function of $a$ between them. Therefore it generates a closed embedded hypersurface, which is symmetric with respect to $\left\{a=0\right\}$. Its principal curvatures $\kappa$ and $\nu$ are positive.

If this hypersurface is a sphere, then $\sigma_r$ is constant, and by \eqref{eq-ss} the support function $-\left\langle X,N\right\rangle$ is constant. Thus the sphere is centered at the origin, and it is $\Sph^n(\delta_n)$. This is not possible, because $\Sph^n(\delta_n)$ meets the axis at distance $\delta_n<a_0$ from the origin.
\end{proof}

\subsection{Counting critical points}
The sets $S_0$ and $S_1$ suffice to find one solution. To distinguish several solutions in Theorem \ref{thm-bands}, we count the critical points of the distance to the origin along the profile. Lemma \ref{cx-count} below shows that two of these points do not collide in the interior, so the count can change only at the stopping point. We denote by the subscript $x$ the derivative with respect to $x$, so that $\partial_x=-\partial_a$ and $b_x=-u$. Let
\begin{equation}\label{cx-Z}
Z=x-bu=\tfrac12\left(x^2+b^2\right)_x,\qquad\text{so that}\qquad Z_x=1+u^2-b\,u_x=\left(1+u^2\right)\left(1-\beta w\right)
\end{equation}
by \eqref{cx-e2}. Since $bu=\frac{b\sin\theta}{\cos\theta}=\frac{\sin\theta}\nu$, we have $Z\to a_0-\frac1{\kappa_0}>0$ as $x\to a_0$ by \eqref{cx-pole}. Let $K(a_0)$ be the number of zeros of $Z$ in the open interval $(x_*,a_0)$.

\begin{lemma}\label{cx-count}
For $a_0>\delta_n$ the zeros of $Z$ in $[x_*,a_0)$ are simple, and $K(a_0)$ is finite. If $\bar a_0\in S_0\cup S_1$, then $K$ is constant in a neighborhood of $\bar a_0$. If $\bar a_0>\delta_n$ does not belong to $S_0\cup S_1$, then $K(a_0)\in\left\{K(\bar a_0),K(\bar a_0)+1\right\}$ for $a_0$ close to $\bar a_0$.
\end{lemma}

\begin{proof}
\emph{Step 1: the zeros of $Z$ are simple.} Suppose that $Z=Z_x=0$ at a point. Then $x=bu$ and $\beta w=1$, that is, $\kappa=\nu$. Let $R=\sqrt{x^2+b^2}=b\sqrt{1+u^2}$ be the distance of this point to the origin. Then
\[
F=\frac{b+xu}{\sqrt{1+u^2}}=\frac{b\left(1+u^2\right)}{\sqrt{1+u^2}}=R\qquad\text{and}\qquad\kappa=\nu=\frac1{b\sqrt{1+u^2}}=\frac1R ,
\]
and \eqref{cx-eq} gives $\binom nrR^{-r}=R^{1/\alpha}$, that is, $R=\delta_n$. The circle of radius $\delta_n$ centered at the origin is also a solution of \eqref{cx-sys}, and its slope at this point is $\frac{db}{da}=-\frac ab=\frac xb=u$. By uniqueness the curve is this circle. This is a contradiction, because the circle meets the axis at distance $\delta_n<a_0$ from the origin. Thus the zeros of $Z$ are simple. Since $Z>0$ close to $x=a_0$, they are contained in a compact interval, and hence they are finitely many.

\smallskip
\emph{Step 2: the number of zeros on the extended curves.} Fix $\bar a_0>\delta_n$, and let $\bar s$ correspond to the stopping point of the curve that starts at $\bar a_0$. As in the proof of Lemma \ref{cx-open}, there is $\varepsilon>0$ such that, for $a_0$ close to $\bar a_0$, the curves extend to $\left[0,\bar s+\varepsilon\right]$ and depend continuously on $a_0$. We consider $Z=-a-\frac{\sin\theta}\nu$ as a function of $s$ along the extended curves. Since $Z>0$ near the pole and $x'=-\cos\theta\neq0$ away from it, a zero of $Z$ is simple with respect to $s$ if and only if it is simple with respect to $x$. Taking $\varepsilon$ small, we may assume that for $\bar a_0$ the zeros of $Z$ in $\left[0,\bar s+\varepsilon\right]$ are simple and that $Z\neq0$ in $\left(\bar s,\bar s+\varepsilon\right]$.

We show that for $a_0$ close to $\bar a_0$ the number of zeros of $Z$ in $\left[0,\bar s+\varepsilon\right]$ is the same. By \eqref{cx-a} and \eqref{cx-T}, $Z$ is a continuous function of $b$ and $a_0$ up to $b=0$, where it is positive. Taking $b_1$ smaller, we have $Z>0$ for $0\leq b\leq b_1$ and every $a_0$ close to $\bar a_0$. After the point with $b=b_1$ the curve depends smoothly on $a_0$. By the implicit function theorem each zero of $Z$ persists for $a_0$ close to $\bar a_0$ and is unique in an interval that does not depend on $a_0$. Outside these intervals $\left|Z\right|$ is bounded from below by a positive constant for $\bar a_0$, and hence $Z$ does not vanish there for $a_0$ close to $\bar a_0$.

\smallskip
\emph{Step 3: the stopping point and the value of $K$.} We compare the positions of these zeros and of the stopping point. The stopping point depends continuously on $a_0$. Indeed, $a'>0$ where $a=0$ and $\theta'<0$ where $\theta=0$. By the implicit function theorem the values of $s$ at which the extended curve reaches $a=0$ or $\theta=0$ close to $\bar s$ depend smoothly on $a_0$, and the stopping point corresponds to the smallest of them.

If $\bar a_0\in S_0$, then $Z=x_*>0$ at the stopping point, and if $\bar a_0\in S_1$, then $Z=-bu<0$ there. In both cases $Z$ does not vanish close to $\bar s$ for $a_0$ close to $\bar a_0$. Hence the number of zeros before the stopping point does not change, and $K$ is constant in a neighborhood of $\bar a_0$.

If $\bar a_0$ does not belong to $S_0\cup S_1$, then $x_*=u=0$ and $Z=0$ at the stopping point. For $a_0$ close to $\bar a_0$ the extended curve has one zero of $Z$ close to $\bar s$. If this zero is before the stopping point, then $K(a_0)=K(\bar a_0)+1$. Otherwise $K(a_0)=K(\bar a_0)$.
\end{proof}

The parity of $K$ distinguishes $S_0$ and $S_1$. Since $Z$ is positive near the pole and changes sign at every interior zero, $K(a_0)$ is even on $S_0$ and odd on $S_1$.

\section{Curves close to the sphere}\label{sec-near}

For the sphere we have $a=\theta=0$ at the stopping point, and $Z$ vanishes identically. To see which of $a$ and $\theta$ vanishes first and how many zeros $Z$ has after a small outward displacement of the pole, we study the first variation of the radial distance.

We first linearize \eqref{eq-ss} at the sphere. Let $X_t$, with $\left|t\right|$ small, be a smooth family of hypersurfaces such that $X_0$ is an open subset of $\Sph^n(\delta_n)$ and
\[
\left.\frac{\partial X_t}{\partial t}\right|_{t=0}=fN .
\]
Let $A$ be the shape operator of $X_t$. All the derivatives below are taken at $t=0$. We have
\[
\frac{\partial N}{\partial t}=-\nabla f,\qquad\frac{\partial A}{\partial t}=\nabla^2f+fA^2\qquad\text{and}\qquad\frac\partial{\partial t}\left(-\left\langle X,N\right\rangle\right)=-f+\left\langle X,\nabla f\right\rangle .
\]
On $\Sph^n(\delta_n)$ we have $A=\delta_n^{-1}I$ and $\left\langle X,\nabla f\right\rangle=0$. We regard $f$ as a function on the unit sphere $\Sph^n$, with Laplacian $\Delta$. Then
\[
\tr\frac{\partial A}{\partial t}=\delta_n^{-2}\left(\Delta f+nf\right)\qquad\text{and}\qquad\frac{\partial\sigma_r}{\partial t}=\binom{n-1}{r-1}\delta_n^{1-r}\tr\frac{\partial A}{\partial t}=\frac rn\binom nr\delta_n^{-r-1}\left(\Delta f+nf\right).
\]
Since $\sigma_r=\binom nr\delta_n^{-r}$ and $\sigma_r^\alpha=\delta_n$ on $\Sph^n(\delta_n)$, we obtain
\[
\frac{\partial\sigma_r^\alpha}{\partial t}=\alpha\,\frac{\sigma_r^\alpha}{\sigma_r}\,\frac{\partial\sigma_r}{\partial t}=\frac{\alpha r}n\left(\Delta f+nf\right).
\]
If every $X_t$ satisfies \eqref{eq-ss}, then $\frac{\alpha r}n\left(\Delta f+nf\right)=-f$, that is,
\begin{equation}\label{eq-linsphere}
\frac{\alpha r}n\,\Delta f+(\alpha r+1)\,f=0
\end{equation}
on the corresponding open subset of $\Sph^n$.

Equation \eqref{eq-linsphere} is $\Delta f+\lambda f=0$ with $\lambda=\frac{n(\alpha r+1)}{\alpha r}>0$. Let $\varphi\in[0,\pi]$ be the distance in $\Sph^n$ to one of the poles. For a function $v=v(\varphi)$ we have
\[
\Delta v=v''+(n-1)\cot\varphi\,v' ,
\]
where a prime denotes the derivative with respect to $\varphi$. This gives the differential equation in \eqref{cx-lin} below. We need the sign of $v'$ at the equator $\left\{\varphi=\pi/2\right\}$ and the number of its zeros.

\begin{lemma}\label{lem-sign}
For $\lambda>0$ let $v_\lambda$ be the solution of
\begin{equation}\label{cx-lin}
v''+(n-1)\cot\varphi\,v'+\lambda v=0,\qquad v(0)=1,\qquad v'(0)=0 ,
\end{equation}
and let $\lambda_l=l(l+n-1)$. The following assertions hold:
\begin{itemize}
\item[(i)] if $\lambda<\lambda_2$, then $v_\lambda'(\pi/2)<0$,
\item[(ii)] if $\lambda>\lambda_{2m}$ for some integer $m\geq1$, then $v_\lambda'$ has at least $m$ zeros in $(0,\pi/2)$, all of them simple.
\end{itemize}
\end{lemma}

\begin{proof}
\emph{Step 1: the solution $v_\lambda$ and its dependence on $\lambda$.} To treat the singular endpoint $\varphi=0$, set $t=(1-\cos\varphi)/2$. Substitution in \eqref{cx-lin} gives the regular solution
\[
 v_\lambda(\varphi)=\sum_{k=0}^\infty c_k(\lambda)t^k,\qquad
 c_0=1,\qquad c_{k+1}=\frac{\lambda_k-\lambda}{(k+1)(k+n/2)}\,c_k .
\]
The multiplier in the recurrence tends to $1$ uniformly for $\lambda$ in compact sets. Thus the series and its first two derivatives in $t$ converge uniformly for $t$ in compact subsets of $[0,1)$ and $\lambda$ in compact sets. Since each $c_k$ is a polynomial in $\lambda$, both $v_\lambda$ and $v_\lambda'$ depend continuously on $\lambda$. To prove uniqueness, let $W$ be the Wronskian of two regular solutions. By \eqref{cx-lin}, $W$ is a constant multiple of $\sin^{1-n}\varphi$. Since $W$ is bounded at the pole, this constant is zero, and the two solutions are proportional.

For $\lambda=\lambda_l$ we have $v_\lambda(\varphi)=G_l(\cos\varphi)$, where $G_l$ is the multiple of the Gegenbauer polynomial of degree $l$ and parameter $\frac{n-1}2$ with $G_l(1)=1$. This polynomial has the parity of $l$ and it has $l$ simple zeros, which lie in $(-1,1)$. The functions $G_l(\cos\varphi)$ are, up to multiples, the rotational eigenfunctions of $-\Delta$ on $\Sph^n$, and $\lambda_l$ are the corresponding eigenvalues.

\smallskip
\emph{Step 2: proof of (i).} We first show that if $\lambda>0$ and $v_\lambda'(\pi/2)=0$, then $\lambda=\lambda_l$ for some even $l\geq2$. Indeed, since $v_\lambda'(\pi/2)=0$, the function equal to $v_\lambda(\varphi)$ for $\varphi\leq\pi/2$ and to $v_\lambda(\pi-\varphi)$ for $\varphi\geq\pi/2$ is of class $C^2$ and satisfies the equation in $[0,\pi]$. It is an eigenfunction of the Laplacian of $\Sph^n$ that is rotational and even with respect to the equator. Hence it is a multiple of $G_l(\cos\varphi)$, and $l$ is even.

Therefore $v_\lambda'(\pi/2)$ does not vanish for $\lambda\in(0,\lambda_2)$. Since it depends continuously on $\lambda$, it has the same sign for all these values. For $\lambda=\lambda_1=n$, which belongs to this interval, we have $v_\lambda=\cos\varphi$ and $v_\lambda'(\pi/2)=-1$. Thus this sign is negative.

\smallskip
\emph{Step 3: the zeros of $v_\lambda'$ are simple.} Differentiating \eqref{cx-lin} we see that $v'=v_\lambda'$ satisfies
\[
v'''+(n-1)\cot\varphi\,v''-\frac{n-1}{\sin^2\varphi}\,v'+\lambda v'=0 ,
\]
and multiplying by $\sin^{n-1}\varphi$ we obtain
\begin{equation}\label{cx-vprime}
\left(\sin^{n-1}\varphi\;v''\right)'+\sin^{n-1}\varphi\left(\lambda-\frac{n-1}{\sin^2\varphi}\right)v'=0 .
\end{equation}
This is a linear equation of second order for $v'$. If $v'$ and $v''$ vanished at the same point of $(0,\pi/2]$, then $v'$ would vanish identically and $v_\lambda$ would be constant, which is not possible by \eqref{cx-lin} because $\lambda>0$ and $v_\lambda(0)=1$. Hence the zeros of $v'$ are simple.

\smallskip
\emph{Step 4: the zeros of $v_\lambda'$ for $\lambda=\lambda_{2m}$.} Let $v_*=v_\lambda$ for $\lambda=\lambda_{2m}$, so that $v_*'=-\sin\varphi\,G_{2m}'(\cos\varphi)$. Since $G_{2m}$ has $2m$ zeros in $(-1,1)$, by Rolle's theorem $G_{2m}'$ has at least $2m-1$ zeros in this interval. Its degree is $2m-1$, so these are all its zeros and they are simple. Since $G_{2m}'$ is odd, one of them is zero and $m-1$ of them are positive. The positive zeros correspond to points $\varphi\in(0,\pi/2)$, and the zero at the origin corresponds to $\varphi=\pi/2$. Thus the zeros of $v_*'$ in $[0,\pi/2]$ are $0=s_0<s_1<\cdots<s_m=\pi/2$.

\smallskip
\emph{Step 5: comparison and proof of (ii).} Let $\lambda>\lambda_{2m}$. We show that $v'$ vanishes in each of the $m$ intervals $(s_{i-1},s_i)$, which gives (ii). Otherwise, after changing signs, $v'>0$ and $v_*'>0$ in one of these intervals. We multiply \eqref{cx-vprime} for $v'$ by $v_*'$, we multiply \eqref{cx-vprime} for $v_*'$ by $v'$, and we subtract. We obtain
\[
H'=-\left(\lambda-\lambda_{2m}\right)\sin^{n-1}\varphi\;v_*'\,v'<0,\qquad\text{where}\qquad H=\sin^{n-1}\varphi\left(v_*'\,v''-v'\,v_*''\right).
\]
Thus $H$ is strictly decreasing in the interval. On the other hand, since $v_*'$ vanishes at the endpoints and is positive between them, we have $v_*''(s_{i-1})\geq0$ and $v_*''(s_i)\leq0$. By continuity $v'\geq0$ at the endpoints, and hence
\[
H(s_{i-1})=-\left.\sin^{n-1}\varphi\;v'\,v_*''\right|_{\varphi=s_{i-1}}\leq0\qquad\text{and}\qquad H(s_i)=-\left.\sin^{n-1}\varphi\;v'\,v_*''\right|_{\varphi=s_i}\geq0 ,
\]
where $H(s_0)=0$ because $\sin^{n-1}\varphi$ vanishes at $\varphi=0$. This is a contradiction.
\end{proof}

We now return to the nonlinear profiles. The equatorial slope of the radial variation determines whether $a_0\in S_0$ in part (i), while its interior critical points give a lower bound for $K$ in part (ii).

\begin{lemma}\label{cx-l3}
The following assertions hold for every $a_0>\delta_n$ sufficiently close to $\delta_n$:
\begin{itemize}
\item[(i)] if $\alpha_2<\alpha<\frac1r$, then $a_0\in S_0$,
\item[(ii)] if $\alpha<\alpha_{2m}$ for some integer $m\geq2$, then $K(a_0)\geq m$.
\end{itemize}
\end{lemma}

\begin{proof}
\emph{Step 1: the derivative of $\rho$ with respect to $a_0$.} Let $\varphi$ be the angle at the origin measured from the negative part of the axis. The circle of radius $\delta_n$ is transversal to the rays that start at the origin. By continuous dependence, there is $\varepsilon>0$ such that for $a_0$ close to $\delta_n$ the curve, extended beyond the stopping point, is given in polar coordinates by a function $\rho(\varphi,a_0)$, $0\leq\varphi\leq\frac\pi2+\varepsilon$, with
\[
a=-\rho\cos\varphi,\qquad b=\rho\sin\varphi,\qquad\rho(\varphi,\delta_n)=\delta_n\qquad\text{and}\qquad\rho(0,a_0)=a_0 .
\]
Let $v=\partial\rho/\partial a_0$ at $a_0=\delta_n$. We first show that $v=v_\lambda$ with
\[
\lambda=\frac{n(\alpha r+1)}{\alpha r}=n+\frac n{\alpha r} .
\]
The function $\rho$ is smooth for $\varphi>0$. Indeed, for every small $b_2>0$ the values of $\nu$ and $a$ at $b=b_2$ depend smoothly on $a_0$, by \eqref{cx-T} and \eqref{cx-a}, and after this point the curve is a solution of the smooth system \eqref{cx-sys}. Moreover, all the curves satisfy \eqref{eq-ss}. For fixed $\varphi$, the derivative of the position with respect to $a_0$ at $a_0=\delta_n$ is $-vN$, because $-N$ is the radial direction on the sphere. Hence $f=-v$ satisfies \eqref{eq-linsphere} for $\varphi>0$, and $v$ is a solution of the equation in \eqref{cx-lin}.

We compute the limit of $v$ at the pole. The solution $\nu$ of \eqref{cx-T} depends smoothly on $a_0$ as an element of $C^0\left([0,b_1]\right)$. Hence \eqref{cx-a} gives $\partial a/\partial a_0=-1+O(b^2)$ near the axis, where $a=a(b,a_0)$. Differentiating the identity $a\left(\rho\sin\varphi,a_0\right)=-\rho\cos\varphi$ with respect to $a_0$ at $a_0=\delta_n$ we obtain
\[
v\left(\cos\varphi+a_b\sin\varphi\right)=-\frac{\partial a}{\partial a_0}=1+O(b^2).
\]
Since $a_b\to0$ as $b\to0$, we conclude that $v(\varphi)\to1$ as $\varphi\to0$. The solutions of the equation in \eqref{cx-lin} that are bounded near $\varphi=0$ are the multiples of $v_\lambda$, because, by reduction of order, the other solutions grow like $\log\varphi$ if $n=2$ and like $\varphi^{2-n}$ if $n\geq3$. Therefore $v=v_\lambda$.

Since $\lambda_l-n=(l-1)(l+n)$, for $l\geq2$ we have $\lambda<\lambda_l$ if and only if $\alpha>\alpha_l$, and $\lambda>\lambda_l$ if and only if $\alpha<\alpha_l$. Moreover, $\partial\rho/\partial\varphi=0$ for $a_0=\delta_n$, and hence for $\varphi>0$
\[
\frac1{a_0-\delta_n}\,\frac{\partial\rho}{\partial\varphi}(\varphi,a_0)\longrightarrow v'(\varphi)\qquad\text{as }a_0\to\delta_n ,
\]
uniformly on compact intervals.

\smallskip
\emph{Step 2: proof of (i).} In this case $0<\lambda<\lambda_2$, and $v'(\pi/2)<0$ by Lemma \ref{lem-sign}(i). It follows that $\partial\rho/\partial\varphi<0$ at $\varphi=\pi/2$ for $a_0>\delta_n$ close to $\delta_n$. At $\varphi=\pi/2$ we have $a=0$, $\partial a/\partial\varphi=\rho$ and $\partial b/\partial\varphi=\partial\rho/\partial\varphi$. Hence
\[
\tan\theta=\frac{\partial b/\partial\varphi}{\partial a/\partial\varphi}=\frac1\rho\,\frac{\partial\rho}{\partial\varphi}<0 .
\]
Since $\theta=\pi/2$ at the pole and $a<0$ for $\varphi<\pi/2$, the angle $\theta$ vanishes at a point of the curve with $a<0$. Thus $a_0\in S_0$.

\smallskip
\emph{Step 3: proof of (ii).} In this case $\lambda>\lambda_{2m}$, so $v'$ has at least $m$ simple zeros in $(0,\pi/2)$ by Lemma \ref{lem-sign}(ii). Choose $m$ of them and disjoint closed intervals around them in $(0,\pi/2)$ such that $v'$ has opposite signs at the endpoints of each interval. For $a_0>\delta_n$ close to $\delta_n$, $\partial\rho/\partial\varphi$ also has opposite signs at the endpoints of each interval. Since $\rho^2=x^2+b^2$, the chain rule and \eqref{cx-Z} give
\[
\rho\,\frac{\partial\rho}{\partial\varphi}=\frac12\left(x^2+b^2\right)_x\frac{\partial x}{\partial\varphi}=Z\,\frac{\partial x}{\partial\varphi} .
\]
On the sphere $x=\delta_n\cos\varphi$, and hence $\partial x/\partial\varphi<0$ on these intervals for $a_0$ close to $\delta_n$. Thus $Z$ has opposite signs at the endpoints of each interval, and it vanishes in each of them.

These zeros are before the stopping point. Indeed, on the sphere $a=-\delta_n\cos\varphi<0$ and $\theta=\frac\pi2-\varphi>0$ for $0\leq\varphi<\pi/2$. By continuous dependence we still have $a<0$ and $\theta>0$ up to the rightmost endpoint of the intervals for $a_0$ close to $\delta_n$. Therefore $K(a_0)\geq m$.
\end{proof}

\section{Long curves}\label{sec-long}

We show that $a_0\in S_1$ and $K(a_0)=1$ for all sufficiently large $a_0$. Fix $0<\alpha r<1$. We work on $[x_*,a_0)$, where $b_x=-u$ and, by \eqref{cx-e2} and Lemma \ref{cx-l1}, $u$ is increasing in $x$.

To motivate the estimates, suppose that $u$ and $w$ are small away from the pole. Formally replacing $w$ by $0$ and $1+u^2$ by $1$ in \eqref{cx-e1} gives $b^{\alpha r}\left(b+xu\right)=\mu^{\alpha r+1}$. Since $\left(b^{\alpha r+1}\right)_x=-(\alpha r+1)\,b^{\alpha r}u$, this is a linear equation for $b^{\alpha r+1}$. Its solution with $b(a_0)=0$ is
\[
 b^{\alpha r+1}=\mu^{\alpha r+1}\left(1-\left(\frac x{a_0}\right)^{\alpha r+1}\right).
\]
Differentiating, we see that $u\sim\frac\mu{a_0}\left(\frac x{a_0}\right)^{\alpha r}$ as $x/a_0\to0$ in this model. Thus $u/x$ behaves like a positive multiple of $x^{\alpha r-1}$ in the model. Since $\alpha r<1$, we look for a point on the actual curve where $(u/x)_x<0$ and a way to propagate this sign toward the equator. We therefore consider
\[
 V=u+x\,u_a=u-x\,u_x=-x^2\left(\frac ux\right)_x\qquad\text{for }x>0 .
\]
At $x=0$ we use $V=u+xu_a$. If $\theta=0$ at the stopping point, then $V=x_*u_a\leq0$ there. In the proof of Lemma \ref{cx-l4} we compare $u/x$ at two points to find a point where $V>0$, and we show that $V$ remains positive up to the stopping point. For this we use the estimate \eqref{cx-small}, which gives $w=O\left(a_0^{-2}\right)$ at the two comparison points and $w=O\left(a_0^{-1}\right)$ close to the equator.

\begin{lemma}\label{cx-est}
Let $0<\alpha r<1$. There are constants $\eta\in\left(0,\frac14\right)$ and $C,c_1>0$, depending only on $n$, $r$ and $\alpha$, such that for $a_0$ sufficiently large and $x\geq x_*$ we have
\begin{gather}
\mu^{\alpha r+1}-b^{\alpha r+1}\leq\mu^{\alpha r+1}\left(\frac x{a_0}\right)^{\alpha r+1},\label{cx-low}\\
b^{\alpha r+1}\leq\tfrac12\,\mu^{\alpha r+1}\qquad\text{if }x\geq(1-2\eta)a_0,\label{cx-half}\\
c_1\leq b\leq C\qquad\text{and}\qquad u\leq\frac C{a_0}\qquad\text{if }x\leq(1-\eta)a_0,\label{cx-bounds}\\
w\leq\frac C{a_0(1+x)}+C\exp\left(-c_1a_0^2\right)\qquad\text{if }x\leq(1-2\eta)a_0.\label{cx-small}
\end{gather}
\end{lemma}

\begin{proof}
We denote by $C$ and $c_1$ positive constants that depend only on $n,r,\alpha$, and also on $\eta$ after $\eta$ is chosen, and whose value may change.

\smallskip
\emph{Step 1: lower bound for $b$.} Since $w\geq0$ and $\alpha r<1$, \eqref{cx-e1} gives $b^{\alpha r}(b+xu)\geq\mu^{\alpha r+1}$. Let $\psi=\mu^{\alpha r+1}-b^{\alpha r+1}$. Then $\psi_x=(\alpha r+1)b^{\alpha r}u$ and the inequality is $x\psi_x\geq(\alpha r+1)\psi$, that is,
\[
\left(\frac\psi{x^{\alpha r+1}}\right)_x=\frac{x\psi_x-(\alpha r+1)\psi}{x^{\alpha r+2}}\geq0 .
\]
Hence $\psi/x^{\alpha r+1}$ is nondecreasing in $x$. As $x\to a_0$ we have $b\to0$ and $\psi\to\mu^{\alpha r+1}$. Therefore $\psi/x^{\alpha r+1}\leq\mu^{\alpha r+1}/a_0^{\alpha r+1}$, which gives \eqref{cx-low} for $x>0$ and, by continuity, also at $x=0$ if $x_*=0$.

\smallskip
\emph{Step 2: upper bounds for $b$ and $u$.} We have $bu=\sin\theta/\nu$, so $bu\to1/\kappa_0<a_0$ as $x\to a_0$ by \eqref{cx-pole}, and $bu<x$ near the starting point. Consider the largest interval that ends at $a_0$ and in which $bu<x$. We show that $\beta w\leq1$ in this interval. Where $\beta w\geq1$, the first term on the right hand side of \eqref{cx-e3} is nonpositive and the second one is negative, so $w_a<0$, that is, $w$ is increasing in $x$. If $\beta w>1$ at some point $x=x_1$ of the interval, then $\beta w$ would be increasing in $[x_1,a_0)$, and its limit as $x\to a_0$ would be larger than $1$. This is impossible because $\beta w=1$ at the starting point. Hence $\beta w\leq1$. Since $\sqrt{1+u^2}\leq1+u$, \eqref{cx-e1} gives
\begin{equation}\label{cx-up}
b^{\alpha r}\left(b+xu\right)\leq C\left(1+u\right)^{1-\alpha r}
\end{equation}
in this interval.

We use \eqref{cx-up} for $x\geq1$. Where $u\leq1$ the right hand side is bounded, and we obtain $b\leq C$ and $b^{\alpha r}u\leq C/x$. Hence $bu=b^{1-\alpha r}\,b^{\alpha r}u\leq C/x$. Where $u\geq1$ the right hand side is at most $Cu^{1-\alpha r}$, and we obtain $x\,b^{\alpha r}u\leq Cu^{1-\alpha r}$, that is, $(bu)^{\alpha r}\leq C/x$. Since $\frac1{\alpha r}>1$ and $x\geq1$, in this case
\[
b\leq bu\leq Cx^{-\frac1{\alpha r}}\leq\frac Cx .
\]

Let $R_0\geq1$ be such that $C/x<x$ for $x\geq R_0$. Then $bu<x$ for every $x\geq R_0$. Otherwise, let $x_1\geq R_0$ be the largest number with $bu=x_1$ at $x=x_1$. The previous estimates hold for $x>x_1$ and, by continuity, at $x_1$, and they give $bu\leq C/x_1<x_1$ there, a contradiction. Hence $\beta w\leq1$ and $b\leq C$ for $x\geq R_0$.

To choose $\eta$, let $0<\eta<1/4$ and $a_0\geq 2R_0$. Fix $x\in[x_*,a_0)$ with $x\geq(1-2\eta)a_0$. Then $x\geq a_0/2\geq R_0$. If $u(x)\geq1$, the preceding bound gives $b(x)\leq Ca_0^{-1/(\alpha r)}$. Otherwise, since $u$ increases to infinity as $x$ approaches $a_0$, there is a unique $x_2\in(x,a_0)$ with $u(x_2)=1$. On $[x,x_2]$ we have $u\leq1$, so
\[
\left|\left(b^{\alpha r+1}\right)_x\right|=(\alpha r+1)\,b^{\alpha r}u\leq\frac C{a_0} .
\]
Integrating from $x$ to $x_2$ and using $x_2-x\leq2\eta a_0$ and $b(x_2)\leq Ca_0^{-1/(\alpha r)}$, we obtain in both cases
\[
b^{\alpha r+1}\leq Ca_0^{-\frac{\alpha r+1}{\alpha r}}+C\eta\qquad\text{for }x\geq(1-2\eta)a_0 ,
\]
with $C$ independent of $\eta$. We fix $\eta$ such that $C\eta\leq\frac14\,\mu^{\alpha r+1}$. Then \eqref{cx-half} holds for $a_0$ large.

We now prove \eqref{cx-bounds}. For $x\leq(1-\eta)a_0$ the right hand side of \eqref{cx-low} is at most $(1-\eta)^{\alpha r+1}\mu^{\alpha r+1}$, which gives the lower bound for $b$. Since $b$ is concave as a function of $a$ and vanishes at $a=-a_0$, its derivative $u$ is at most the slope of the chord from the pole, that is, $u\leq\frac b{a_0-x}$. For $R_0\leq x\leq(1-\eta)a_0$ we obtain $u\leq\frac C{\eta a_0}$. For $x\leq R_0$ we have $u\leq u(R_0)\leq\frac C{a_0}$, because $u$ is increasing in $x$, and
\[
b(x)=b(R_0)+\int_x^{R_0}u(t)\,dt\leq C+R_0\,u(R_0)\leq C .
\]
This gives \eqref{cx-bounds}. Moreover $w\leq C$ for $x\leq(1-\eta)a_0$. If $x\geq R_0$ this follows from $\beta w\leq1$, and if $x\leq R_0$ it follows from \eqref{cx-e1}, whose left hand side is bounded.

\smallskip
\emph{Step 3: estimate of $w$.} Let $x\leq(1-\eta)a_0$. By \eqref{cx-bounds} we have $xu\leq C$, and hence $c_1\leq b+xu\leq C$. Since $w\leq C$, the terms on the right hand side of \eqref{cx-e3} satisfy
\[
\alpha r\,u\left(1-\beta w\right)\leq\frac C{a_0}\qquad\text{and}\qquad-\beta w\,\frac{x-bu}{b+xu}=-\frac{\beta\,x\,w}{b+xu}+\frac{\beta w\,b\,u}{b+xu}\leq-c_1\,x\,w+\frac C{a_0} .
\]
The factor $\frac{1+w}{\alpha b}$ lies between two positive constants. Hence
\[
w_a\leq\frac C{a_0}-c_1\,x\,w .
\]
Since $w_x=-w_a$, this inequality is
\[
\left(e^{-c_1x^2/2}\,w\right)_x\geq-\frac C{a_0}\,e^{-c_1x^2/2}.
\]
Let $x\leq(1-2\eta)a_0$ and $x_3=(1-\eta)a_0$. Integrating from $x$ to $x_3$ and multiplying by $e^{c_1x^2/2}$ we obtain
\[
w(x)\leq e^{-c_1\left(x_3^2-x^2\right)/2}\,w(x_3)+\frac C{a_0}\,e^{c_1x^2/2}\int_x^\infty e^{-c_1t^2/2}\,dt .
\]
We have $w(x_3)\leq C$ and
\[
x_3^2-x^2\geq\left((1-\eta)^2-(1-2\eta)^2\right)a_0^2=\eta\left(2-3\eta\right)a_0^2,\qquad\int_x^\infty e^{-c_1t^2/2}\,dt\leq\frac C{1+x}\,e^{-c_1x^2/2}.
\]
This gives \eqref{cx-small} with a smaller constant $c_1$.
\end{proof}

We now obtain $V>0$ at one point by the mean value theorem, and we propagate this sign up to the stopping point by \eqref{cx-e3}.

\begin{lemma}\label{cx-l4}
If $0<\alpha r<1$, then $a_0\in S_1$ and $K(a_0)=1$ for every sufficiently large $a_0$.
\end{lemma}

\begin{proof}
Suppose that $a_0\notin S_1$. Then $\theta=0$ at the point with $x=x_*$. Let $\eta$ be the constant of Lemma \ref{cx-est}. We denote by $C$ and $C'$ positive constants that depend only on $n,r,\alpha$, and we fix below a number $\varepsilon\in\left(0,\frac14\right)$ with the same dependence. We denote by $O\left(a_0^{-2}\right)$ the functions bounded by a multiple of $a_0^{-2}$ that may depend also on $\varepsilon$. We obtain a contradiction for $a_0$ large.

\smallskip
\emph{Step 1: a point where $V>0$.} At $x=x_*$ we have $u=0$, and \eqref{cx-e1} gives $b^{\alpha r+1}=\mu^{\alpha r+1}\left(1+w\right)^\alpha\geq\mu^{\alpha r+1}$. Hence $b\geq\mu$ at this point, and \eqref{cx-half} shows that $x_*<(1-2\eta)a_0$. Let $J$ be the set of the numbers $x\geq x_*$ with $\frac\varepsilon2a_0\leq x\leq(1-2\eta)a_0$. On $J$ we have $u\leq C/a_0$ and $w=O\left(a_0^{-2}\right)$ by Lemma \ref{cx-est}, because $x\geq\frac\varepsilon2a_0$ in \eqref{cx-small}. Hence $\left(1+w\right)^\alpha\left(1+u^2\right)^{\frac{1-\alpha r}2}=1+O\left(a_0^{-2}\right)$. As in the proof of that lemma let $\psi=\mu^{\alpha r+1}-b^{\alpha r+1}$, so that $\psi_x=(\alpha r+1)b^{\alpha r}u$. Then \eqref{cx-e1} gives
\begin{equation}\label{cx-first}
b^{\alpha r+1}+x\,b^{\alpha r}u=\mu^{\alpha r+1}+O\left(a_0^{-2}\right),\qquad\text{that is,}\qquad x\psi_x=(\alpha r+1)\psi+O\left(a_0^{-2}\right).
\end{equation}
Dividing by $x^{\alpha r+2}$ we obtain
\[
\left(\frac\psi{x^{\alpha r+1}}\right)_x=O\left(a_0^{-2}\right)x^{-\alpha r-2} .
\]
We integrate from $x$ to $(1-2\eta)a_0$ and multiply by $x^{\alpha r+1}$. The result is
\begin{equation}\label{cx-psi}
\psi=\gamma\left(\frac x{a_0}\right)^{\alpha r+1}+O\left(a_0^{-2}\right)\quad\text{on }J,\qquad\tfrac12\,\mu^{\alpha r+1}\leq\gamma\leq C ,
\end{equation}
where $\gamma=(1-2\eta)^{-(\alpha r+1)}\psi\left((1-2\eta)a_0\right)$. The bounds for $\gamma$ hold because $\frac12\,\mu^{\alpha r+1}\leq\psi\leq\mu^{\alpha r+1}$ at $x=(1-2\eta)a_0$ by \eqref{cx-half}.

If $x_*\geq\frac\varepsilon2a_0$, then $x_*\in J$, and \eqref{cx-psi} gives $\psi(x_*)>0$ for $a_0$ large. This is a contradiction, because $b\geq\mu$ and hence $\psi\leq0$ at $x=x_*$. Thus $x_*<\frac\varepsilon2a_0$, and $J$ contains the points $\frac\varepsilon2a_0$ and $\varepsilon a_0$.

Since $x\psi_x=(\alpha r+1)\,x\,b^{\alpha r}u$, by \eqref{cx-first} and \eqref{cx-psi} we have
\[
\frac ux=\frac{x\,b^{\alpha r}u}{b^{\alpha r}\,x^2}=\frac{\gamma\left(\frac x{a_0}\right)^{\alpha r+1}+O\left(a_0^{-2}\right)}{b^{\alpha r}\,x^2}\qquad\text{on }J .
\]
By \eqref{cx-low}, $b\geq\mu\left(1-\varepsilon^{\alpha r+1}\right)^{\frac1{\alpha r+1}}$ at $x=\varepsilon a_0$, and by \eqref{cx-psi}, $\psi>0$ and hence $b<\mu$ at $x=\frac\varepsilon2a_0$. Therefore the quotient of the values of $u/x$ at $\frac\varepsilon2a_0$ and at $\varepsilon a_0$ is
\[
\frac{2^{-(\alpha r+1)}+O\left(a_0^{-2}\right)}{1+O\left(a_0^{-2}\right)}\cdot4\cdot\left(\frac{b(\varepsilon a_0)}{b\left(\frac\varepsilon2a_0\right)}\right)^{\alpha r}\geq2^{1-\alpha r}\left(1-\varepsilon^{\alpha r+1}\right)^{\frac{\alpha r}{\alpha r+1}}+O\left(a_0^{-2}\right).
\]
Since $\alpha r<1$, this number is larger than $1$ if $\varepsilon$ is small, depending only on $\alpha r$, and $a_0$ is large. Thus $u/x$ is larger at $\frac\varepsilon2a_0$ than at $\varepsilon a_0$, and by the mean value theorem there is $x_0\in\left(\frac\varepsilon2a_0,\varepsilon a_0\right)$ with $\left(\frac ux\right)_x<0$. Since $V=-x^2\left(\frac ux\right)_x$, we have $V>0$ at $x=x_0$.

\smallskip
\emph{Step 2: $V$ remains positive.} Let $x_*\leq x\leq x_0$, so $x\leq\varepsilon a_0$. Since $x_a=-1$, we have $V_a=u_a-u_a+x\,u_{aa}=x\,u_{aa}$. Differentiating \eqref{cx-e2} and using \eqref{cx-e2} again for $u_a$ we obtain
\begin{equation}\label{cx-uaa}
u_{aa}=-\frac{\beta(1+u^2)}b\,w_a+\frac{\beta(1+u^2)}b\,w\left(\frac ub+\frac{2\beta u\,w}b\right)\geq-\frac{\beta(1+u^2)}b\,w_a .
\end{equation}
Thus a lower bound for $V_a$ follows from an upper bound for $w_a$.

To estimate $w_a$ we write \eqref{cx-e3} in terms of $V$. By \eqref{cx-e2} and the definition of $V$ we have $V-u=x\,u_a$, that is,
\[
\beta w\,x=\frac{b\left(u-V\right)}{1+u^2}\geq0 .
\]
In \eqref{cx-e3} we separate the terms with $x$ and with $bu$ in the last fraction. Since $\frac{bu}{b+xu}\leq u$, we obtain
\begin{align*}
\frac{\alpha\,b\,w_a}{1+w}&=\alpha r\,u\left(1-\beta w\right)+\beta w\,\frac{bu}{b+xu}-\frac{\beta w\,x}{b+xu}\\
&\leq\left(\alpha r+\beta w\right)u-\frac{u-V}{\left(1+u^2\right)\left(1+xu/b\right)} .
\end{align*}
By Lemma \ref{cx-est}, $u\leq C/a_0$, $w\leq C/a_0$ and $xu/b\leq C'\varepsilon$, where $C$ and $C'$ do not depend on $\varepsilon$. Hence, with other constants $C$ and $C'$ of the same type,
\[
\frac1{\left(1+u^2\right)\left(1+xu/b\right)}\geq1-C'\varepsilon-\frac C{a_0} .
\]
Where $V\geq0$ we have $0\leq u-V\leq u$, and therefore
\[
\frac{\alpha\,b\,w_a}{1+w}\leq\left(\alpha r+\frac C{a_0}\right)u-\left(u-V\right)+\left(C'\varepsilon+\frac C{a_0}\right)u\leq V-\left(1-\alpha r-C'\varepsilon-\frac C{a_0}\right)u .
\]
We now fix $\varepsilon$, small enough for the inequality in Step 1 and such that $C'\varepsilon<\frac{1-\alpha r}2$. Both conditions depend only on $n$, $r$ and $\alpha$. Then the quantity in parentheses is positive for $a_0$ large. It follows that $w_a\leq CV$ where $V\geq0$, and by \eqref{cx-uaa}
\[
V_a=x\,u_{aa}\geq-C\,x\,V\geq-C\varepsilon a_0\,V\qquad\text{where }V\geq0 .
\]
Hence $\left(e^{C\varepsilon a_0a}\,V\right)_a\geq0$ while $V\geq0$. Since $V>0$ at $x_0$, as in the proof of Lemma \ref{cx-l1} we conclude that $V>0$ for $x_*\leq x\leq x_0$. At $x=x_*$ we have $u=0$ and $V=x_*u_a\leq0$, a contradiction. Hence $a_0\in S_1$ for $a_0$ large.

\smallskip
\emph{Step 3: the number $K(a_0)$.} Let $a_0$ be large. Since $a_0\in S_1$, we have $x_*=0$, and $Z=-bu<0$ at $x=0$. By Step 2 of the proof of Lemma \ref{cx-est}, there is a constant $R_0$, depending only on $n$, $r$ and $\alpha$, such that $Z=x-bu>0$ for $x\geq R_0$. Hence all the zeros of $Z$ are in $(0,R_0)$, and there is at least one. For $0\leq x\leq R_0$ we have $\beta w<1$ by \eqref{cx-small}, and $Z_x>0$ by \eqref{cx-Z}. Therefore $Z$ has one zero, and $K(a_0)=1$.
\end{proof}

We are now ready to prove Theorems \ref{thm-convex} and \ref{thm-bands}.

\begin{proof}[Proof of Theorem \ref{thm-convex}]
The assumption $\frac n{n+2}<\alpha r<1$ is the same as $\alpha_2<\alpha<\frac1r$. By Lemma \ref{cx-l3}(i) the set $S_0$ is not empty, and by Lemma \ref{cx-l4} the set $S_1$ is not empty. The theorem follows from Lemma \ref{cx-l2}.
\end{proof}

\begin{proof}[Proof of Theorem \ref{thm-bands}]
\emph{Step 1: a value of $a_0$ with $K(a_0)=k$.} Since $\alpha<\alpha_{2m}\leq\alpha_4<\frac1r$, we have $\alpha r<1$. Let $1\leq k\leq m-1$. By Lemma \ref{cx-l3}(ii), $K(a_0)\geq m>k$ for $a_0$ close to $\delta_n$, and by Lemma \ref{cx-l4}, $K(a_0)=1\leq k$ for $a_0$ large. Hence the set of the $a_0>\delta_n$ with $K(a_0)\leq k$ is nonempty and different from $(\delta_n,\infty)$. Since $(\delta_n,\infty)$ is connected, this set has a boundary point $\bar a_0$ in this interval. In every neighborhood of $\bar a_0$ the function $K$ takes a value $\leq k$ and a value $\geq k+1$.

By Lemma \ref{cx-count}, $\bar a_0$ does not belong to $S_0\cup S_1$, and these two values belong to $\left\{K(\bar a_0),K(\bar a_0)+1\right\}$ if the neighborhood is small. Thus $K(\bar a_0)\leq k$ and $K(\bar a_0)+1\geq k+1$, that is, $K(\bar a_0)=k$. As in the proof of Lemma \ref{cx-l2}, the curve that starts at distance $\bar a_0$ and its reflection generate a closed, strictly convex self-shrinker $\Sigma_k$ different from the sphere.

\smallskip
\emph{Step 2: the self-shrinkers are pairwise noncongruent.} The critical points of $\left|X\right|$ on $\Sigma_k$ are the two poles, the points on the hyperplane of symmetry and the points with $Z=0$ on both sides of this hyperplane, which form $2k$ spheres of dimension $n-1$. Thus the critical set has $2k+3$ connected components.

Suppose that a rigid motion $X\mapsto OX+p$, with $O$ orthogonal, maps one of these self-shrinkers to another. The principal curvatures at corresponding points are the same and the inner normal $N$ is mapped to $ON$. Hence \eqref{eq-ss} for the two hypersurfaces gives
\[
-\left\langle X,N\right\rangle=\sigma_r^\alpha=-\left\langle OX+p,ON\right\rangle=-\left\langle X,N\right\rangle-\left\langle p,ON\right\rangle ,
\]
that is, $\left\langle p,ON\right\rangle=0$ everywhere. The normals of a closed hypersurface cover $\Sph^n$, so $p=0$. Then the motion preserves $\left|X\right|$ and maps critical points to critical points. For different values of $k$ the numbers of components are different, and therefore $\Sigma_1,\ldots,\Sigma_{m-1}$ are pairwise noncongruent.
\end{proof}

\begin{proof}[Proof of Corollary \ref{cor-count}]
Let $0<\alpha<\alpha_4$. Since the sequence $\alpha_{2m}$ decreases to zero, there is a unique integer $m\geq2$ such that
\[
\alpha_{2m+2}\leq\alpha<\alpha_{2m},
\]
and $m\to\infty$ as $\alpha\to0^+$. By Theorem \ref{thm-bands}, $N_{n,r}(\alpha)\geq m-1$. Hence, by \eqref{eq-res},
\[
\sqrt{\alpha}\,N_{n,r}(\alpha)\geq(m-1)\sqrt{\alpha_{2m+2}}=\sqrt{\frac nr}\,\frac{m-1}{\sqrt{(2m+1)(2m+n+2)}}.
\]
The right-hand side tends to $\frac12\sqrt{\frac nr}$ as $m\to\infty$.
\end{proof}

\begin{proof}[Proof of Corollary \ref{cor-lp}]
Let $\alpha=\frac1{1-p}$. The first assumption on $p$ is $r<\frac1\alpha<\frac{r(n+2)}n$, that is, $\frac n{n+2}<\alpha r<1$, and the second one is $\frac1\alpha>\frac{3r(n+4)}n$, that is, $\alpha<\alpha_4$. The support function of a self-shrinker given by Theorem \ref{thm-convex} in the first case, and by Theorem \ref{thm-bands} in the second case, is a positive solution of the equation. It is not constant, because the self-shrinker is not a sphere centered at the origin.
\end{proof}

\section{Self-shrinkers close to the sphere}\label{sec-bif}

In Section \ref{sec-near} we varied the pole with $\alpha$ fixed. The shooting argument then produced closed profiles that need not be close to the sphere. For Theorem \ref{thm-bif} we allow $\alpha$ to vary and solve the support function equation on the whole sphere. This also allows odd spherical harmonics, since we no longer impose reflection symmetry across the equator.

\begin{proof}[Proof of Theorem \ref{thm-bif}(i)]
\emph{Step 1: the equation for the support function.} We describe a closed, strictly convex hypersurface by its support function $h$ on the unit sphere $\Sph^n$ with metric $g$. The principal curvatures are the inverses of the eigenvalues of $\nabla^2h+hg$ with respect to $g$, and $h=-\left\langle X,N\right\rangle$ for the inward normal $N$. We write $E(\nabla^2h+hg)$ for the function $\sigma_r$ of the principal curvatures. Then \eqref{eq-ss} is $E(\nabla^2h+hg)=h^{1/\alpha}$. The function $E$ is homogeneous of degree $-r$ in $h$. Hence $h=\delta_n(1+u)$ satisfies this equation if and only if $\delta_n^{-r}E\left(\nabla^2u+(1+u)g\right)=\delta_n^{1/\alpha}(1+u)^{1/\alpha}$. Since $\delta_n^{r+1/\alpha}=\binom nr$, this is
\[
\Phi(u,\alpha)=\binom nr^{-1}E\left(\nabla^2u+(1+u)g\right)-(1+u)^{1/\alpha}=0 .
\]
Let $\mathcal X$ and $\mathcal Y$ be the spaces of functions in $C^{3,\gamma}(\Sph^n)$ and $C^{1,\gamma}(\Sph^n)$, $0<\gamma<1$, that are invariant under the rotations around a fixed axis. Then $\Phi$ is a smooth map from a neighborhood of $\left(0,\alpha_l\right)$ in $\mathcal X\times\R$ to $\mathcal Y$, and $\Phi(0,\alpha)=0$ for every $\alpha$.

\smallskip
\emph{Step 2: the kernel and the image of the linearization.} Let $v\in\mathcal X$ and let $b_1,\ldots,b_n$ be the eigenvalues of $\nabla^2v+vg$. For $h=1+tv$ the eigenvalues of $\nabla^2h+hg$ are $1+tb_i$, and the principal curvatures are $1-tb_i+O(t^2)$. Hence
\[
\left.\frac\partial{\partial t}E\left(g+t\left(\nabla^2v+vg\right)\right)\right|_{t=0}=-\binom{n-1}{r-1}\sum_{i=1}^nb_i=-\frac rn\binom nr\left(\Delta v+nv\right),
\]
and therefore
\[
D_u\Phi(0,\alpha)v=-\frac rn\left(\Delta v+nv\right)-\frac1\alpha\,v .
\]
On the spherical harmonics of degree $k$ we have $\Delta v=-k(k+n-1)v$, and $k(k+n-1)-n=(k-1)(k+n)$. Thus on them this operator is the multiplication by $\frac rn(k-1)(k+n)-\frac1\alpha$. For $\alpha=\alpha_l$ this number is zero if and only if $k=l$. The rotationally invariant spherical harmonics of degree $l$ are the multiples of the normalized harmonic $Y_l$. Thus the kernel of $D_u\Phi(0,\alpha_l)$ in $\mathcal X$ is spanned by $Y_l$.

We now describe the image of $D_u\Phi(0,\alpha_l)$. Let $f\in\mathcal Y$. By the Fredholm alternative for the operator $\Delta+l(l+n-1)$, the equation $D_u\Phi(0,\alpha_l)v=f$ has a solution if and only if $f$ is orthogonal in $L^2(\Sph^n)$ to the spherical harmonics $P$ of degree $l$. The mean of $P$ over the rotations around the axis is a multiple of $Y_l$. Since $f$ is invariant under these rotations, the condition is that $f$ is orthogonal to $Y_l$. In this case $v\in C^{3,\gamma}(\Sph^n)$ by the Schauder estimates, and the mean of $v$ over the rotations is a solution in $\mathcal X$. Therefore the image is the space of the functions in $\mathcal Y$ that are orthogonal to $Y_l$, which has codimension one. Moreover,
\[
\left.\frac{\partial}{\partial\alpha}D_u\Phi(0,\alpha)Y_l\right|_{\alpha=\alpha_l}=\frac1{\alpha_l^2}\,Y_l
\]
does not belong to this image.

\smallskip
\emph{Step 3: the family of self-shrinkers.} By Theorems 1.7 and 1.18 of Crandall and Rabinowitz \cite{CrR} there are smooth curves $u(t)$ in $\mathcal X$ and $\alpha(t)$ in $\R$, defined for $|t|$ small, with $\Phi\left(u(t),\alpha(t)\right)=0$, $\alpha(0)=\alpha_l$ and $u(t)=t\,Y_l+o(t)$ in $C^{3,\gamma}$. For $t\neq0$ small the hypersurface $\Sigma_t$ with support function $\delta_n\left(1+u(t)\right)$, where $\delta_n$ corresponds to $\alpha(t)$, is closed and rotational. It is strictly convex because $u(t)$ is small in $C^2$, so that $\nabla^2u(t)+\left(1+u(t)\right)g$ is close to $g$ and hence positive definite, and it is smooth by elliptic regularity. The support function of the sphere of radius $R$ and center $p$ is $R+\left\langle p,\xi\right\rangle$, which is the sum of a constant and a spherical harmonic of degree one, and $u(t)$ is not of this form because its component in the direction of $Y_l$ does not vanish. Hence $\Sigma_t$ is not a sphere.

As $t\to0$, $h_t=\delta_n\left(\alpha(t)\right)\left(1+u(t)\right)$ converges in $C^{3,\gamma}$ to the constant $\delta_n(\alpha_l)$, where we have made the dependence of the radius on $\alpha$ explicit. Hence the inverse Gauss maps $X_t(\xi)=h_t(\xi)\xi+\nabla h_t(\xi)$ converge in $C^{2,\gamma}$ to $\xi\mapsto\delta_n(\alpha_l)\xi$.
\end{proof}

To obtain solutions on both sides of $\alpha_2$, we show that $\alpha'(0)\neq0$ along the family of degree two. Projecting the second-order equation onto the kernel eliminates the unknown second-order correction to the profile and leaves a scalar equation for $\alpha'(0)$.

\begin{proof}[Proof of Theorem \ref{thm-bif}(ii)]
\emph{Step 1: the coefficient of $t^2$ in $\Phi\left(u(t),\alpha(t)\right)$.} Let $u(t)$ and $\alpha(t)$ be the curves in the proof of (i) for $l=2$. Let $z\in[-1,1]$ be the coordinate of the axis on $\Sph^n$. We take
\[
Y=\frac{(n+1)z^2-1}n
\]
and write $u(t)=t\,Y+t^2v+o(t^2)$ and $\alpha(t)=\alpha_2+\alpha'(0)\,t+o(t)$. Let $\varphi$ be the distance in $\Sph^n$ to the pole $z=1$, so that $z=\cos\varphi$. The eigenvalues of the Hessian of a function $f(\varphi)$ are $f''$ and $\cot\varphi\,f'$, the second one with multiplicity $n-1$. For $Y$ they are
\[
Y''=-\frac{2(n+1)}n\left(2z^2-1\right)\qquad\text{and}\qquad\cot\varphi\,Y'=-\frac{2(n+1)}n\,z^2 .
\]
Adding $Y$ we see that the eigenvalues of $\nabla^2Y+Yg$ are
\[
b_1=\frac{2n+1-3(n+1)z^2}n\qquad\text{and}\qquad b_2=-\frac{1+(n+1)z^2}n\quad\text{with multiplicity }n-1 .
\]
If $\nabla^2h+hg$ has eigenvalues $\rho_1$ and $\rho_2$, with multiplicities $1$ and $n-1$, then
\[
\binom nr^{-1}E\left(\nabla^2h+hg\right)=\frac{n-r}n\,\rho_2^{-r}+\frac rn\,\rho_1^{-1}\rho_2^{1-r}.
\]
For $h=1+tY$ we have $\rho_1=1+tb_1$ and $\rho_2=1+tb_2$, and we use the expansions
\begin{gather*}
\rho_1^{-1}=1-tb_1+t^2b_1^2+O(t^3),\qquad\rho_2^{-r}=1-r\,tb_2+\tfrac{r(r+1)}2\,t^2b_2^2+O(t^3),\\
\rho_2^{1-r}=1-(r-1)\,tb_2+\tfrac{r(r-1)}2\,t^2b_2^2+O(t^3),\\
(1+tY)^{1/\alpha_2}=1+\tfrac1{\alpha_2}\,tY+\tfrac1{2\alpha_2}\left(\tfrac1{\alpha_2}-1\right)t^2Y^2+O(t^3).
\end{gather*}
Hence the coefficient of $t^2$ in $\Phi(tY,\alpha_2)$ is
\[
\Psi=\frac rn\left(b_1^2+(r-1)\,b_1b_2+\frac{n(r+1)-2r}2\,b_2^2\right)-\frac1{2\alpha_2}\left(\frac1{\alpha_2}-1\right)Y^2 ,
\]
where the coefficient of $b_2^2$ comes from $\frac{(n-r)(r+1)}2+\frac{r(r-1)}2=\frac{n(r+1)-2r}2$. Since $\Phi(0,\alpha)=0$ for every $\alpha$, Taylor's formula gives
\[
\Phi(u,\alpha)=D_u\Phi(0,\alpha)u+\tfrac12D_u^2\Phi(0,\alpha)[u,u]+o\left(\left\|u\right\|^2\right).
\]
We substitute $u=u(t)$ and $\alpha=\alpha(t)$ and take the coefficient of $t^2$. The quadratic term contributes $\frac12D_u^2\Phi(0,\alpha_2)[Y,Y]$, which is equal to $\Psi$ because $D_u\Phi(0,\alpha_2)Y=0$. In the linear term, $t^2v$ contributes $D_u\Phi(0,\alpha_2)v$, and the term $\alpha'(0)\,t$ of $\alpha(t)$ contributes $\alpha'(0)\,\frac\partial{\partial\alpha}D_u\Phi(0,\alpha)Y$ at $\alpha=\alpha_2$, which was computed in the proof of (i). Since $\Phi\left(u(t),\alpha(t)\right)=0$, we obtain
\begin{equation}\label{eq-second}
D_u\Phi(0,\alpha_2)v+\frac{\alpha'(0)}{\alpha_2^2}\,Y+\Psi=0 .
\end{equation}

\smallskip
\emph{Step 2: the means on $\Sph^n$.} The first term in \eqref{eq-second} is orthogonal to $Y$ in $L^2(\Sph^n)$, because $D_u\Phi(0,\alpha_2)$ is symmetric in $L^2(\Sph^n)$ and $Y$ belongs to its kernel. Let $\left\langle\,\cdot\,\right\rangle$ be the mean on $\Sph^n$. We have
\[
\left\langle z^2\right\rangle=\frac1{n+1},\qquad\left\langle z^4\right\rangle=\frac3{(n+1)(n+3)}\qquad\text{and}\qquad\left\langle z^6\right\rangle=\frac{15}{(n+1)(n+3)(n+5)}.
\]
Let $y=(n+1)z^2$. Then $nY=y-1$, $nb_1=2n+1-3y$, $nb_2=-(1+y)$, and
\[
\left\langle y-1\right\rangle=0,\qquad\left\langle(y-1)\,y\right\rangle=\frac{2n}{n+3}\qquad\text{and}\qquad\left\langle(y-1)\,y^2\right\rangle=\frac{12n(n+1)}{(n+3)(n+5)} .
\]
We compute one of the means that we need. Expanding $\left(2n+1-3y\right)^2$ and using these values we obtain
\[
n^3\left\langle b_1^2\,Y\right\rangle=\left\langle\left(2n+1-3y\right)^2(y-1)\right\rangle=-\frac{12n(2n+1)}{n+3}+\frac{108n(n+1)}{(n+3)(n+5)}=-\frac{24n(n-1)(n+2)}{(n+3)(n+5)} .
\]
The other means are computed in the same way. With $q=\frac2{n^2(n+3)(n+5)}$ we obtain
\begin{gather*}
\left\langle b_1^2\,Y\right\rangle=-12(n-1)(n+2)\,q,\qquad\left\langle b_1b_2\,Y\right\rangle=-2(n-7)(n+2)\,q,\\
\left\langle b_2^2\,Y\right\rangle=8(n+2)\,q,\qquad\left\langle Y^3\right\rangle=4(n-1)\,q .
\end{gather*}
Moreover $n^2\left\langle Y^2\right\rangle=\left\langle(y-1)^2\right\rangle=\left\langle(y-1)\,y\right\rangle$, and hence $\left\langle Y^2\right\rangle=\frac2{n(n+3)}$. Since $\frac1{\alpha_2}=\frac{r(n+2)}n$, the definition of $\Psi$ gives
\begin{align*}
\left\langle\Psi\,Y\right\rangle&=\frac{r(n+2)\,q}n\left(-12(n-1)-2(r-1)(n-7)+4\left(n(r+1)-2r\right)-2(n-1)\left(\frac{r(n+2)}n-1\right)\right)\\
&=-\frac{4r(n-r)(n+1)(n+2)}{n^2}\,q=-\frac{8r(n-r)(n+1)(n+2)}{n^4(n+3)(n+5)} .
\end{align*}

\smallskip
\emph{Step 3: the sign of $\alpha'(0)$.} Multiplying \eqref{eq-second} by $Y$ and taking the mean we obtain
\[
\alpha'(0)=-\alpha_2^2\,\frac{\left\langle\Psi\,Y\right\rangle}{\left\langle Y^2\right\rangle}=\frac{4(n-r)(n+1)}{rn(n+2)(n+5)}>0 .
\]
Therefore $t\mapsto\alpha(t)$ is a diffeomorphism from a neighborhood of $0$ onto a neighborhood of $\alpha_2$. For $\alpha\neq\alpha_2$ in this neighborhood we have $\alpha=\alpha(t)$ with $t\neq0$, and we take $\Sigma_\alpha=\Sigma_t$. The convergence to a sphere as $\alpha\to\alpha_2$ was obtained in the proof of (i).
\end{proof}

\section{Final remarks}\label{sec-final}

For $r=n$ the formula for $\alpha'(0)$ in the proof of Theorem \ref{thm-bif} gives $\alpha'(0)=0$. The first remark describes what is known in this case.

\begin{remark}\label{rem-resgauss}
Let $r=n$. Then $\alpha_2=\frac1{n+2}$, and the ellipsoids centered at the origin with the volume of the unit ball are self-shrinkers for $\alpha=\alpha_2$. For $\alpha\neq\frac1{n+2}$ close to $\frac1{n+2}$ the sphere is the only closed, strictly convex self-shrinker, by Brendle, Choi and Daskalopoulos \cite{BCD} if $\alpha>\frac1{n+2}$ and by the recent works of Wan \cite{Wan}, Liu and Lu \cite{LiuL} and Rajpal \cite{Raj} if $\alpha<\frac1{n+2}$.

For $0<\alpha<\alpha_3=1/[2(n+3)]$, Andrews \cite[Corollaries 21 and 22]{An2} obtained nonspherical examples with the symmetries of a regular simplex. For $n=2$ he also anticipated rotational examples for small $\alpha$. Andrews and Rajpal \cite[Corollary 9.3]{AR} proved that rotational examples exist throughout $(0,\alpha_3)$. For $\alpha$ slightly above $\alpha_3$, Liu and Lu \cite{LiuL} obtained nonspherical examples with simplex symmetry for $n\geq7$, and Gao and Wan \cite{GW} obtained rotational examples for $n\geq11$.

Several self-shrinkers for the same exponent are also known for $r=n$. For curves, that is, for $n=1$, the classification of Andrews \cite{An3} gives a self-shrinker with the symmetries of a regular $k$-gon for every $k\geq3$ with $\alpha<\frac1{k^2-1}$, which is the number $\alpha_k$ in \eqref{eq-res} for $n=r=1$, and the number of these curves tends to infinity as $\alpha\to0$.

For $n\geq3$ and $\alpha<\alpha_4=1/[3(n+4)]$, Andrews \cite[Corollary 22]{An2} also obtained examples with the symmetries of a hypercube. Du, Liu and Lu \cite[Theorem 1.1]{DLL} proved that at least two noncongruent nonspherical solutions exist in this range and also for $n=2$ and $\alpha<1/40$. For $r<n$, Theorem \ref{thm-bands} gives a lower bound growing like $\alpha^{-1/2}$ even within the class of rotational solutions with equatorial reflection symmetry.
\end{remark}

The self-shrinkers of Theorems \ref{thm-convex} and \ref{thm-bands} also give complete, noncompact examples.

\begin{remark}\label{rem-prod}
Let $1\leq r\leq k-1$ and $k\leq n-1$, let $\alpha$ satisfy the assumption of Theorem \ref{thm-convex} or of Theorem \ref{thm-bands} with $n$ replaced by $k$, and let $\Sigma^k\subset\R^{k+1}$ be a self-shrinker given by the theorem. Then $\Sigma^k\times\R^{n-k}$ is a complete, noncompact, convex self-shrinker in $\R^{n+1}$ with bounded second fundamental form, and it is different from the hyperplanes and from the products of spheres and Euclidean spaces.
\end{remark}

The next remark compares the results with a gap condition.

\begin{remark}\label{rem-gap}
Let $A$ be the shape operator and let $P_{r-1}$ be the Newton transformation, given by $P_0=I$ and $P_j=\sigma_jI-AP_{j-1}$. On a strictly convex hypersurface $P_{r-1}$ is positive definite, and $\left|\sqrt{P_{r-1}}\,A\right|^2=\tr\left(P_{r-1}A^2\right)$. For every $\alpha>0$, the sphere is the only closed, strictly convex self-shrinker with
\begin{equation}\label{eq-gapcond}
\sigma_r^{\alpha-1}\left|\sqrt{P_{r-1}}\,A\right|^2\leq r ,
\end{equation}
and equality holds on the sphere. Indeed, let $F=\sigma_r^\alpha=-\left\langle X,N\right\rangle>0$ and let $X^\top$ be the tangent part of $X$. Then $\nabla F=AX^\top$. Since $\nabla_YX^\top=Y-FAY$ for every tangent vector $Y$, the Codazzi equation gives
\[
\operatorname{Hess}F=\nabla_{X^\top}A+A-FA^2 ,
\]
where $\operatorname{Hess}F$ is regarded as a symmetric operator. We have $\tr\left(P_{r-1}\nabla_{X^\top}A\right)=\left\langle X,\nabla\sigma_r\right\rangle$ and $\tr\left(P_{r-1}A\right)=r\sigma_r$. Composing with $P_{r-1}$, taking the trace and multiplying by $\sigma_r^{\alpha-1}$ we obtain
\[
\sigma_r^{\alpha-1}\tr\left(P_{r-1}\operatorname{Hess}F\right)-\frac1\alpha\left\langle X,\nabla F\right\rangle=F\left(r-\sigma_r^{\alpha-1}\left|\sqrt{P_{r-1}}\,A\right|^2\right).
\]
If \eqref{eq-gapcond} holds, the right hand side is nonnegative. Since $P_{r-1}$ is positive definite, $F$ is constant by the maximum principle. Thus $AX^\top=0$. Since $A$ is positive definite, $X^\top=0$ and $\left|X\right|$ is constant.

Hence the function on the left of \eqref{eq-gapcond} takes values larger than $r$ on the self-shrinkers of this paper, and Theorems \ref{thm-convex} and \ref{thm-bands} show that this inequality cannot be omitted for the exponents in these theorems. By Theorem \ref{thm-bif}(i), for exponents close to each $\alpha_l$ there are self-shrinkers different from the sphere on which this function is arbitrarily close to $r$.
\end{remark}

The last remark concerns numerical computations.

\begin{remark}\label{rem-num}
We computed numerically the self-shrinkers of Theorem \ref{thm-convex} for $(n,r)=(2,1)$, $(3,1)$, $(3,2)$, $(4,1)$, $(4,3)$ and $(5,3)$. The computations suggest that for each exponent tested in this range there is exactly one $a_0>\delta_n$ for which the two events occur simultaneously, and that the ratio between the largest and the smallest principal curvature tends to infinity as $\alpha r\to1$. For $\alpha=\frac{\alpha_4+\alpha_6}2$ in Theorem \ref{thm-bands}, the numerical value of $a_0/\delta_n$ is approximately $1.343$, $1.336$, $1.348$ and $1.355$ for $(n,r)=(2,1)$, $(3,1)$, $(3,2)$ and $(4,3)$, respectively. For $(n,r)=(3,2)$ and several exponents with $2\leq m\leq5$ and $\alpha_{2m+2}\leq\alpha<\alpha_{2m}$, we found $m-1$ values of $a_0>\delta_n$, one for each $k=1,\ldots,m-1$.
\end{remark}

For $r\leq n-1$, the theorem of Gao, Li and Ma and Theorems \ref{thm-convex} and \ref{thm-bands} decide whether the sphere is the only closed, strictly convex self-shrinker for every $\alpha>0$ outside the interval $[\alpha_4,\alpha_2]$. In this interval Theorem \ref{thm-bif} gives other self-shrinkers for the exponents $\alpha<\alpha_2$ close to $\alpha_2$.

At $\alpha=\alpha_2$ the sphere is locally unique among rotational self-shrinkers in the $C^{3,\gamma}$ topology of their support functions. Indeed, by the local description of the solution set in the theorem of Crandall and Rabinowitz \cite{CrR}, every nearby nonspherical rotational solution lies on the family of Theorem \ref{thm-bif}(i) with $l=2$. Since $\alpha'(0)\neq0$, we have $\alpha(t)\neq\alpha_2$ for all sufficiently small $t\neq0$.

To test whether uniqueness might hold globally in the rotational class, we followed the profile starting at $(-a_0,0)$ until its tangent first became parallel to the axis, continuing past $a=0$ if necessary. Let $a_*(a_0)$ be the axial coordinate at that point. For a closed, strictly convex rotational self-shrinker with poles at $(-a_0,0)$ and $(a_1,0)$, the two arcs from the poles meet at the unique maximum of $b$. Reflecting the second arc across $a=0$ therefore gives the necessary condition
\[
a_*(a_0)+a_*(a_1)=0 .
\]
For each $2\leq n\leq8$ and $1\leq r\leq n-1$, we tested $90$ values of $a_0/\delta_n$ between $0.05$ and $20$, excluding $1$. We found $a_*(a_0)>0$ in every case. This suggests that at $\alpha=\alpha_2$ the sphere is the only closed, strictly convex rotational self-shrinker, even without assuming equatorial symmetry.

\medskip
\noindent\textbf{Question.} Let $1\leq r\leq n-1$. For which $\alpha\in[\alpha_4,\alpha_2]$ is the sphere $\Sph^n(\delta_n)$ the only closed, strictly convex self-shrinker of the flow \eqref{eq-flow}?
\medskip

\subsection*{Acknowledgments}
The author was partially supported by CNPq, grant number 306189/2023-2.

\subsection*{AI statement}
Generative AI tools (Claude, Anthropic, and ChatGPT, OpenAI) were used in the development of proofs, in particular of Theorem \ref{thm-bands}, in numerical experiments and the checking of calculations, in the literature search, and in the drafting and editing of parts of the text. All AI-assisted material was reviewed and edited by the author, who takes full responsibility for the mathematical statements, proofs, and references.

\subsection*{Statements and Declarations}
The author has no competing interests to declare that are relevant to the content of this article. No datasets were generated or analyzed during this study. The numerical computations are described in the text.

\end{document}